\pdfoutput=1
\documentclass[11pt]{article}
\usepackage{geometry}
\usepackage{latexsym}
\usepackage{mathrsfs}
\usepackage{amsfonts}
\usepackage{amssymb}
\usepackage{graphicx}
\usepackage{float}
\usepackage{placeins}
\usepackage{multirow}
\usepackage{booktabs}
\usepackage{array}
\usepackage{longtable}
\usepackage{threeparttable}
\usepackage{bm}
\usepackage{amsmath}
\usepackage{amsthm}
\usepackage{xcolor}
\usepackage{rotating}
\usepackage{enumitem}
\usepackage{algorithm}
\usepackage{algpseudocode}

\usepackage{mathtools}
\usepackage{caption}
\usepackage{comment}
\usepackage{tikz}
\usetikzlibrary{arrows.meta,positioning,calc,shapes.geometric}
\usepackage{url}
\usepackage[numbers]{natbib}
\setcitestyle{numbers,square}



\makeatletter
\@addtoreset{equation}{section}
\makeatother

\usepackage[hidelinks,
breaklinks=true,
bookmarks=true,
bookmarksopen=false,
draft=false]{hyperref}

\newcommand{\R}{\mathbb{R}}
\newcommand{\cA}{\mathcal{A}}
\newcommand{\cD}{\mathcal{D}}
\newcommand{\cE}{\mathcal{E}}
\newcommand{\cF}{\mathcal{F}}
\newcommand{\cI}{\mathcal{I}}
\newcommand{\cK}{\mathcal{K}}
\newcommand{\cL}{\mathcal{L}}
\newcommand{\cR}{\mathcal{R}}

\newcommand{\cN}{\mathcal{N}}
\newcommand{\cP}{\mathcal{P}}
\newcommand{\cQ}{\mathcal{Q}}
\newcommand{\cB}{\mathcal{B}}
\newcommand{\cG}{\mathcal{G}}

\newcommand{\cJ}{\mathcal{J}}
\newcommand{\cS}{\mathcal{S}}
\newcommand{\cV}{\mathcal{V}}

\newcommand{\cZ}{\mathcal{Z}}

\newcommand{\tb}[1]{\textbf{#1}}
\newcommand{\coleq}{\coloneqq}
\newcommand{\inprod}[2]{\langle#1,\,#2\rangle}
\DeclareMathOperator*{\argmin}{argmin}
\DeclareMathOperator{\dom}{dom}
\DeclareMathOperator{\Diag}{Diag}

\newif\ifwide \widetrue
\newcommand{\algBreak}{\textbf{break}}
\newcommand{\algIf}[2]{\textbf{if} #1 \textbf{then} #2}
\newcommand{\algphase}[2][0pt]{\Statex\hspace{#1}\textbf{[\,#2\,]}}
\makeatletter
\newlength{\algkw}
\newcommand{\algbox}[2][]{\settowidth{\algkw}{#1}\parbox[t]{\dimexpr\linewidth-\ALG@thistlm-\algkw-1pt\relax}{\raggedright\leavevmode#2\strut}}
\makeatother
\newcommand{\ours}{BIPPA}

\begin{document}

\newtheorem{property}{Property}[section]
\newtheorem{proposition}{Proposition}[section]
\newtheorem{definition}{Definition}[section]
\newtheorem{lemma}{Lemma}[section]
\newtheorem{corollary}{Corollary}[section]
\newtheorem{theorem}{Theorem}[section]
\newtheorem{remark}{Remark}[section]
\newtheorem{assumption}{Assumption}

\title{A Bregman Proximal Point Method with Bound Identification for Linearly Constrained Optimal Transport}
\author{
Di Hou\thanks{Department of Mathematics, National
University of Singapore, Singapore 119076 ({\tt dihou@u.nus.edu}).}
\and
Tianyun Tang\thanks{Department of Statistics, University of Chicago
({\tt ttang@u.nus.edu}).}
\and
Kim-Chuan Toh\thanks{Department of Mathematics, National
University of Singapore, Singapore 119076 ({\tt mattohkc@nus.edu.sg}).}
}
\date{}\maketitle

\begin{abstract}
We propose a Bregman proximal point method with bound identification,
called \ours{}, for discrete linearly constrained optimal transport.
Its tailored bounded entropy kernel keeps the entries of the transport matrix within their bounds and the slack variables of the inequality side constraints positive through its domain without introducing additional dual variables.
\ours{} first applies inexpensive block coordinate updates to all entries
and uses the resulting reduced costs to fix entries at zero or at their
upper bounds. On the remaining entries, it then solves the proximal
subproblems by a Newton conjugate gradient method, releases incorrectly
fixed entries by pricing, and stops based on the KKT residual of the
original problem. Under the Slater condition and exact proximal steps,
we prove eventual identification of reduced-cost signs and of the inequality constraints active at all optimal solutions, and $R$-linear or
$R$-superlinear convergence of the KKT residual. If the reduced problems also satisfy the Slater condition, \ours{} terminates after finitely many steps with the required accuracy. In our experiments on eleven test
problems from four classes, \ours{} achieves substantial computational
savings over state-of-the-art solvers on CPU and GPU platforms and solves
instances with approximately $268$ million variables to a relative KKT
residual of $10^{-8}$ in less than two minutes on a single NVIDIA GeForce
RTX 3090 GPU.


\end{abstract}

\section{Introduction}\label{sec:intro}
\subsection{Linearly constrained optimal transport}\label{sec:intro-problem}
In this paper, we consider the following linearly constrained optimal
transport (LCOT) problem:
\begin{equation}\label{eq:lcot}
\min\big\{\inprod CP\;\big|\;P\in\Pi(a,b),\ \cA_\cI(P)\leq c_\cI,\
\cA_\cE(P)=c_\cE,\ P\leq U\big\},
\end{equation}
where $C\in\R^{m\times n}$ is a cost matrix, $e_m\in\R^m$ and $e_n\in\R^n$ are the all-ones vectors,
$\Pi(a,b)\coleq\{P\in\R^{m\times n}_+\mid Pe_n=a,\ P^\top e_m=b\}$ is the
set of transport matrices with the marginals $a\in\R^m_{++}$ and
$b\in\R^n_{++}$, $e_m^\top a=e_n^\top b=1$, the side constraints $\cA_\cI(P)\leq c_\cI$ and
$\cA_\cE(P)=c_\cE$ are $r$ linear inequalities and equalities on $P$,
indexed by a partition $[r]=\cI\cup\cE$ with the right-hand side $c\in\R^r$, ordered so that $c=(c_\cE,c_\cI)$, and $U\in(0,+\infty]^{m\times n}$
bounds the entries of $P$, where $U_{ij}=+\infty$ means no bound. We call
$Pe_n=a$ and $P^\top e_m=b$ the marginal constraints. Although the bounds
are linear inequalities as well, we keep them separate, since their
number can reach $mn$ and our method enforces them through the domain of the Bregman distance
rather than as constraints.

Problem~\eqref{eq:lcot} arises in operations research, economics,
finance and machine learning. In resource allocation and transport
planning, capacity constraints bound each entry of the transport
matrix~\cite{korman2015capacity,chu2023ieppa,benamou2015iterative,wu2023double}.
In multi-objective transport, a budget on a second transport cost traces
the Pareto front of two OT costs~\cite{tang2024constrained}. In
constrained variants of random
assignment~\cite{mezard1987solution,aldous2001zeta,tang2024constrained}
and of ranking~\cite{singh2018fairness}, the side constraints are dense
linear constraints on the whole transport matrix. In
martingale OT~\cite{beiglbock2013model,galichon2014stochastic,tang2025martingale}
and in allocation and ranking with balance and diversity
requirements~\cite{celis2018ranking}, the side constraints impose one
linear constraint on each row. We call such side constraints row-wise and the other side constraints dense. For more applications of OT, see~\cite{peyre2019computational}.

Problem~\eqref{eq:lcot} is a linear programming (LP) problem with $mn$
variables, so it can be solved by LP solvers. However, many applications
require accurate solutions for large $m$ and $n$. Interior-point and simplex methods in commercial and open-source LP
solvers~\cite{gurobimanual,ibmcplexmanual,mosekmanual,huangfu2018parallelizing,zanetti2025hipo} are accurate, but their memory and time grow rapidly with
$mn$. Network simplex methods~\cite{dezso2011lemon,ibmcplexmanual}
can be used directly only when there are no side constraints, and specialized simplex methods treat transportation problems with side constraints~\cite{klingman1975constrained,glover1978singly}. First-order LP
methods such as the primal-dual hybrid gradient method PDLP and the
Halpern--Peaceman--Rachford method HPR-LP~\cite{applegate2025pdlp,lu2025cupdlpx,chen2025hprlp,cuoptsoftware}
use only matrix--vector products and run on GPUs, but generally require many iterations for high
accuracy. Sinkhorn-type methods~\cite{sinkhorn1967concerning,cuturi2013sinkhorn,tang2024constrained,tang2025martingale}
and iterative Bregman projections~\cite{benamou2015iterative,wu2023double}
solve an entropically regularized problem, but a fixed regularization
parameter changes the optimal solution~\cite{weed2018entropic}. Entropic
proximal point methods~\cite{xie2020fast,chu2023ieppa,yang2022bregman} remove this
bias, but the Shannon entropy does not enforce upper bounds, so the
bounds become additional constraints with their own dual
variables~\cite{chu2023ieppa}.

A basic optimal solution
of~\eqref{eq:lcot} is an optimal vertex of its feasible set and has at most $m+n+r$ entries strictly between their
bounds~\cite{bertsimas1997lp}. The shortlist method~\cite{gottschlich2014shortlist}, multiscale
methods~\cite{schmitzer2016sparse,schmitzer2019stabilized,oberman2015efficient} and hierarchical
methods~\cite{xia2026halo,xia2026hello} exploit this sparsity of optimal solutions for OT without side constraints by
restricting the computation to a small set of
variables. However, these methods are designed for OT without side
constraints and rely on OT solvers for their subproblems, so they cannot
be applied directly to~\eqref{eq:lcot}. For~\eqref{eq:lcot}, the difficulty is to identify the entries at zero
and at their bounds from an inexpensive approximate solution and to
certify the accuracy without solving the LP in all $mn$ variables. In this paper, we address this difficulty and design an efficient method that computes accurate solutions of~\eqref{eq:lcot} for large $m$ and $n$ by exploiting the sparsity of its optimal solutions.

\subsection{Contributions}\label{sec:intro-contributions}
The main contributions are as follows.
\begin{enumerate}[leftmargin=*]
\item We develop \ours{}, a Bregman proximal point algorithm (BPPA)
with bound identification for~\eqref{eq:lcot}. Its tailored bounded entropy kernel
keeps the entries of the transport matrix within their bounds and the slack variables of the inequality side constraints positive without introducing
additional dual variables. \ours{} has two phases. The full phase computes inexpensive
approximate proximal steps on all $mn$ entries, and the reduced costs at its
last iterate select the entries to fix at their bounds. The reduced phase
continues the BPPA on the remaining entries by a Newton conjugate gradient (Newton-CG) method that
eliminates the row variables in closed form. Pricing releases incorrectly fixed entries, and the residual evaluation
certifies the accuracy for the original problem.

\item Under the Slater condition and for exact proximal steps, we prove
eventual identification of reduced-cost signs and active inequality constraints at all optimal solutions, as well as $R$-linear convergence
of the relative Karush--Kuhn--Tucker (KKT) residual for bounded proximal parameters, which
becomes $R$-superlinear when these parameters decrease geometrically.
We also establish a finite-termination result: if the reduced problems also satisfy the Slater condition, \ours{} returns a solution of~\eqref{eq:lcot} with the required relative KKT residual after finitely many steps, for any output of the full phase.

\item We conduct CPU and GPU experiments on eleven test problems from four
classes and compare \ours{} with commercial and open-source LP solvers and
specialized OT methods. Under the reported settings, \ours{} attains
relative KKT residuals of $10^{-5}$ and $10^{-8}$ on all tested instances,
with substantial time and memory savings over the compared LP solvers.
It  solves instances with approximately $268$ million variables in less than
two minutes on a single NVIDIA GeForce RTX 3090 GPU.
\end{enumerate}
The code and the detailed numerical results are available at
\begin{center}
\url{https://github.com/HouDiOpt/BIPPA-LCOT}
\end{center}

\subsection{Organization}\label{sec:intro-organization}
The rest of the paper is organized as follows.
Section~\ref{sec:framework} presents Algorithm~\ref{alg:main}, and
Section~\ref{sec:implementation} describes the solution of its
proximal subproblems. Section~\ref{sec:convergence} establishes the
convergence and finite
termination, and Section~\ref{sec:numerical} reports the numerical
experiments. Section~\ref{sec:conclusion} concludes the paper.
Appendices~\ref{sec:proofs-method} and~\ref{sec:proofs} give the proofs of the results in
Sections~\ref{sec:framework}--\ref{sec:implementation} and Section~\ref{sec:convergence}, respectively.

\subsection{Notation}\label{sec:notation}
For a positive integer $l$, let $[l]\coleq\{1,\ldots,l\}$. Inequalities, $\max$, $\min$, $\log$ and $\exp$ act entrywise
on vectors and matrices, and $t^+\coleq\max\{t,0\}$ and
$t^-\coleq\max\{-t,0\}$ are applied entrywise. For arrays of the same
size, $(X\odot Y)_{ij}\coleq X_{ij}Y_{ij}$.
On $\R^{m\times n}$, $\inprod XY\coleq\operatorname{tr}(X^\top Y)$ is the
Frobenius inner product, and on $\R^\cJ$ for a finite set $\cJ$, $\inprod{\cdot}{\cdot}$ is the Euclidean inner product. An unsubscripted norm is Euclidean for vectors,
Frobenius for matrices and the induced operator norm for linear maps,
and $\|X\|_1$ and $\|X\|_\infty$ are the sum and the maximum of the
absolute entries. For a convex set, $\operatorname{ri}$ denotes its relative interior. For a tuple of vectors or matrices, $\|(X_1,\ldots,X_l)\|\coleq(\sum_{t=1}^l\|X_t\|^2)^{1/2}$. For an index set $\cJ$, $P_\cJ$ denotes the entries
of $P$ indexed by $\cJ$, and $x_\cJ$ the components of a vector $x$.

\section{Algorithmic framework}\label{sec:framework}
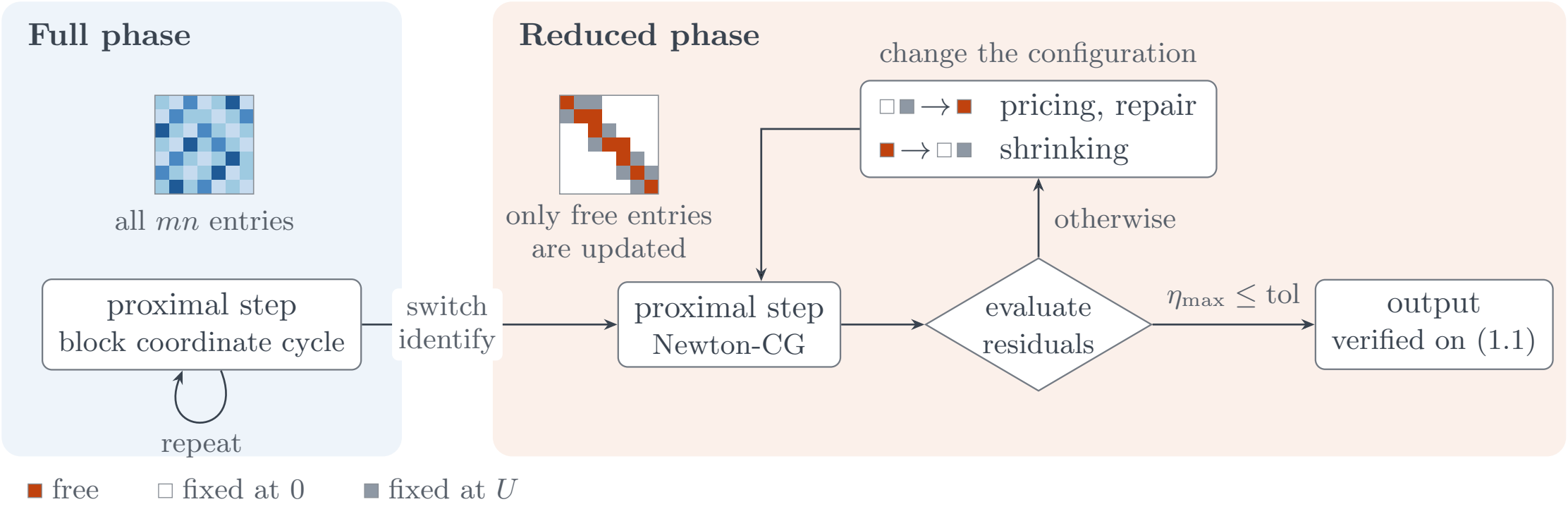
\begin{figure}[!htbp]
\centering
\resizebox{\textwidth}{!}{\definecolor{fInk}{HTML}{39434F}
\definecolor{fFree}{HTML}{C0420E}
\definecolor{fU}{HTML}{8E98A4}
\definecolor{fZero}{HTML}{FFFFFF}
\definecolor{fB1}{HTML}{C6DBEF}
\definecolor{fB2}{HTML}{9ECAE1}
\definecolor{fB3}{HTML}{4A88C2}
\definecolor{fB4}{HTML}{1F5A96}
\definecolor{fBandFull}{HTML}{EEF4FA}
\definecolor{fBandRed}{HTML}{FBF0EA}
\definecolor{fPrice}{HTML}{5A2D91}
\begin{tikzpicture}[
  font=\small, line width=0.5pt, draw=fInk, text=fInk,
  >={Stealth[length=4.2pt,width=3.4pt]},
  box/.style={rectangle, rounded corners=3pt, draw=fInk!70, fill=white, align=center,
              inner xsep=5pt, inner ysep=4pt, minimum height=0.9cm},
  dec/.style={diamond, aspect=1.7, draw=fInk!70, fill=white, align=center, inner sep=1pt},
  flow/.style={->, draw=fInk, line width=0.6pt},
  lab/.style={font=\footnotesize, text=fInk!85, align=center},
  band/.style={rounded corners=6pt, draw=none},
  title/.style={font=\small\bfseries, text=fInk, anchor=north west}
]
\def\cs{0.155}
\newcommand{\icon}[3]{%
  \begin{scope}[shift={(#1,#2)}]
    \foreach \row [count=\i] in {#3}{%
      \foreach \c [count=\j] in \row{%
        \fill[\c] ({(\j-4)*\cs},{(4-\i)*\cs}) rectangle ++(\cs,\cs);}}%
    \draw[fInk!60, line width=0.35pt] (-3*\cs,-3*\cs) rectangle (4*\cs,4*\cs);
  \end{scope}}
\newcommand{\sq}[1]{\tikz[baseline=-0.6ex]\draw[sharp corners,fInk!60,line width=0.3pt,fill=#1] (0,-0.075) rectangle (0.15,0.075);}

\fill[band, fBandFull] (0,-0.15) rectangle (4.4,4.85);
\fill[band, fBandRed] (5.4,-0.15) rectangle (17.2,4.85);
\node[title] at (0.15,4.75) {Full phase};
\node[title] at (5.55,4.75) {Reduced phase};

\icon{2.15}{3.2}{{fB2,fB1,fB3,fB1,fB2,fB4,fB1},{fB1,fB3,fB2,fB2,fB1,fB2,fB3},{fB4,fB2,fB1,fB3,fB2,fB1,fB2},
                 {fB2,fB1,fB4,fB2,fB3,fB2,fB1},{fB1,fB3,fB2,fB1,fB2,fB4,fB2},{fB3,fB2,fB1,fB2,fB4,fB1,fB2},
                 {fB2,fB4,fB2,fB3,fB1,fB2,fB1}}
\node[lab] at (2.23,2.45) {all $mn$ entries};
\node[box] (F) at (2.2,1.3) {proximal step\\[-1pt]{\footnotesize block coordinate cycle}};
\draw[flow] ([xshift=6pt]F.south) .. controls +(0.3,-0.75) and +(-0.3,-0.75) .. node[lab,below=0pt] {repeat} ([xshift=-6pt]F.south);

\node[box] (R) at (8.0,1.3) {proximal step\\[-1pt]{\footnotesize Newton-CG}};
\draw[flow] (F.east) -- (R.west);
\node[lab, fill=white, rounded corners=2pt, inner sep=2pt] at (4.9,1.3) {switch\\[-1pt]identify};

\icon{6.6}{3.2}{{fFree,fU,fU,fZero,fZero,fZero,fZero},{fU,fFree,fFree,fZero,fZero,fZero,fZero},{fZero,fZero,fFree,fU,fZero,fZero,fZero},
                {fZero,fZero,fU,fFree,fFree,fZero,fZero},{fZero,fZero,fZero,fZero,fFree,fU,fZero},{fZero,fZero,fZero,fZero,fU,fFree,fU},
                {fZero,fZero,fZero,fZero,fZero,fU,fFree}}
\node[lab] at (6.68,2.3) {only free entries\\[-1pt]are updated};

\node[dec] (D) at (11.4,1.3) {\footnotesize evaluate\\[-1pt]\footnotesize residuals};
\draw[flow] (R.east) -- (D.west);
\node[box] (O) at (15.75,1.3) {output\\[-1pt]{\footnotesize verified on~\eqref{eq:lcot}}};
\draw[flow] (D.east) -- node[lab,above=1pt] {$\eta_{\max}\le{\rm tol}$} (O.west);

\node[box, align=left, inner xsep=6pt] (C) at (11.4,3.45)
  {\sq{fZero}\,\sq{fU}\,${\to}$\,\sq{fFree}\;\; pricing, repair\\[1pt]
   \sq{fFree}\,${\to}$\,\sq{fZero}\,\sq{fU}\;\; shrinking};
\node[lab, anchor=south] at (C.north) {change the configuration};
\draw[flow] (D.north) -- node[lab,right=1pt] {otherwise} (C.south);
\draw[flow] (C.west) -| ([xshift=10pt]R.north);

\node[lab, anchor=west] at (0.15,-0.5)
  {\sq{fFree}~free\qquad \sq{fZero}~fixed at $0$\qquad \sq{fU}~fixed at $U$};
\end{tikzpicture}}
\caption{Flow of Algorithm~\ref{alg:main}.}\label{fig:flow}
\end{figure}

This section states Algorithm~\ref{alg:main} together with the results
on the bounded kernel and the reduced problems that it uses.
Algorithm~\ref{alg:main} has two phases. The full phase applies
inexpensive approximate steps of the BPPA~\eqref{eq:bppa} to all $mn$
entries. The reduced costs at its last iterate then fix some entries at
zero or at their upper bounds (Section~\ref{sec:identification}). The
reduced phase applies the BPPA steps to the remaining entries, evaluates
the residuals of~\eqref{eq:lcot} after each step
(Section~\ref{sec:certification}) and releases incorrectly fixed entries
(Section~\ref{sec:complete}). Figure~\ref{fig:flow} illustrates this
structure.

\subsection{Bregman proximal point algorithm}\label{sec:bppa}\label{sec:kernel}
Let $A_\ell\in\R^{m\times n}$ be the nonzero coefficient matrix of the side constraint $\ell\in[r]$, so that $\cA(P)\coleq(\inprod{A_\ell}P)_{\ell\in[r]}$, and $\cA_\cI(P)$ and $\cA_\cE(P)$ are its subvectors indexed by $\cI$ and $\cE$. We introduce slack variables $s\in\R^\cI$ and reformulate the inequality side constraints as $\cA_\cI(P)+s=c_\cI$ with $s\geq0$, and collect $P$ and $s$ in the variable
$x\coleq(P,s)\in\R^\cN$ with the index set $\cN\coleq([m]\times[n])\cup\cI$, so that $x_{ij}=P_{ij}$ for $(i,j)\in[m]\times[n]$ and
$x_\ell=s_\ell$ for $\ell\in\cI$. We write $\ell$ for a generic index in $\cN$. We extend $C$ and $U$
to $\cN$ by $C_\ell\coleq0$ and $U_\ell\coleq+\infty$ for $\ell\in\cI$, and let
$\cB\coleq\{\ell\in\cN\mid U_\ell<+\infty\}$ be the set of bounded components, so the slacks are
unbounded. Let
\begin{equation}\label{defLq}
\cL(x)\coleq\big(Pe_n,\ P^\top e_m,\ \cA_\cE(P),\ \cA_\cI(P)+s\big),\quad
q\coleq(a,b,c)\in\R^{m+n+r}.
\end{equation}
Then~\eqref{eq:lcot} is equivalent to the problem
\begin{equation}\label{eq:standard}
\min\big\{\inprod Cx\;\big|\;\cL(x)=q,\ 0\leq x\leq U\big\}
\end{equation}
in the sense that $P$ is feasible (optimal) for~\eqref{eq:lcot} if and only if
$(P,c_\cI-\cA_\cI(P))$ is feasible (optimal) for~\eqref{eq:standard}. We denote the feasible set
of~\eqref{eq:standard} by $\cK$. It is bounded, since $P\geq0$, $Pe_n=a$, $P^\top e_m=b$ and
$e_m^\top a=1$ give $0\leq P_{ij}\leq\min\{a_i,b_j\}\leq1$, and hence $s=c_\cI-\cA_\cI(P)$ is also bounded. For an
iterate $x^k$, we write $P^k$ and $s^k$ for its two parts.

\medskip
\par\noindent\tb{Bounded kernel and proximal steps.}
We use the bounded kernel
\ifwide
\begin{equation}\label{eq:kernel-intro}
\phi(x)\coleq\sum_{\ell\in\cB}\big[x_\ell\log x_\ell+(U_\ell-x_\ell)\log(U_\ell-x_\ell)\big]
+\sum_{\ell\in\cN\setminus\cB}\big[x_\ell\log x_\ell-x_\ell\big],
\end{equation}
\else
\begin{equation}\label{eq:kernel-intro}
\begin{aligned}
\phi(x)&\coleq\sum_{\ell\in\cB}\big[x_\ell\log x_\ell+(U_\ell-x_\ell)\log(U_\ell-x_\ell)\big]\\
&\quad+\sum_{\ell\in\cN\setminus\cB}\big[x_\ell\log x_\ell-x_\ell\big],
\end{aligned}
\end{equation}
\fi
which is the Shannon entropy on $\cN\setminus\cB$, in particular on the slacks.

The bounded kernel $\phi$ in~\eqref{eq:kernel-intro} is a Legendre
function~\cite[Section~26]{rockafellar1970convex}. Indeed, $\phi$ is
separable, and each of its terms is a closed and strictly convex function of
one variable. Each term is differentiable in the interior of its domain,
and its derivative tends to $-\infty$ at the lower end $0$ and, for a bounded
component, to $+\infty$ at the upper end $U_\ell$. The gradient of $\phi$ on the
interior $\{x\mid0<x<U\}$ of its domain is
\begin{equation*}
\nabla\phi(x)_\ell=\begin{cases}
\log\big(x_\ell/(U_\ell-x_\ell)\big),&\ell\in\cB,\\
\log x_\ell,&\ell\in\cN\setminus\cB.
\end{cases}
\end{equation*}
The Bregman distance generated by $\phi$ is
\begin{equation*}
D_{\phi}(x,x')\coleq\phi(x)-\phi(x')-\inprod{\nabla\phi(x')}{x-x'},\qquad 0<x'<U,
\end{equation*}
with $D_{\phi}(x,x')\coleq+\infty$ unless $0\leq x\leq U$.

From $x^0$ with $0<x^0<U$ and with proximal parameters
$\rho_k>0$, the BPPA~\cite{teboulle1992entropic,chen1993proximal,yang2022bregman} computes
\ifwide
\begin{equation}\label{eq:bppa}
x^{k+1}\coleq\argmin\big\{\inprod Cx+\rho_kD_{\phi}(x,x^k)\;\big|\;x\in\cF\big\},\qquad
\cF\coleq\{x\in\R^\cN\mid\cL(x)=q\},
\end{equation}
\else
\begin{equation}\label{eq:bppa}
\begin{gathered}
x^{k+1}\coleq\argmin\big\{\inprod Cx+\rho_kD_{\phi}(x,x^k)\;\big|\;x\in\cF\big\},\\
\cF\coleq\{x\in\R^\cN\mid\cL(x)=q\},
\end{gathered}
\end{equation}
\fi
where $\cF$ is the affine set of the marginal and side constraints and $\cL$ is defined in \eqref{defLq}, so the steps have only equality constraints. Our
method computes these steps approximately.

Throughout the paper, we assume the following Slater condition.

\begin{assumption}\label{ass:interior}
Problem~\eqref{eq:standard} has a feasible point $\widehat x$ with $0<\widehat x<U$.
\end{assumption}

Equivalently,~\eqref{eq:lcot} has a feasible point $\widehat P$ with $0<\widehat P<U$ and
$\cA_\cI(\widehat P)<c_\cI$. The next proposition shows that the bounds need not be imposed as constraints in the proximal steps. Its proof is given in Appendix~\ref{sec:proofs-method}.

\begin{proposition}[Interior proximal steps]\label{prop:kernel}
Suppose that Assumption~\ref{ass:interior} holds, and let $\rho>0$ and $0<x'<U$. Then
$\inprod Cx+\rho D_{\phi}(x,x')$ has a unique minimizer $x$ over $\cF$, and it
satisfies $0<x<U$. In particular, the steps~\eqref{eq:bppa} are well defined and satisfy $0<x^k<U$ for all $k$.
\end{proposition}

Let $y\coleq(\alpha,\beta,w)\in\R^m\times\R^n\times\R^r$ collect the
multipliers of the row marginal, column marginal and side constraints,
respectively. The constraint map $\cL$ has the adjoint
$\cL^*(y)=(\alpha e_n^\top+e_m\beta^\top+\cA^*(w),\,w_\cI)$ with $\cA^*(w)\coleq\sum_{\ell=1}^rw_\ell A_\ell$.
We define the reduced costs by
\ifwide
\begin{equation}\label{eq:reduced-cost}
S(y)\coleq C-\cL^*(y),\quad
S_{ij}(y)=C_{ij}-\alpha_i-\beta_j-\cA^*(w)_{ij}\;\;((i,j)\in[m]\times[n]),\quad S_\ell(y)=-w_\ell\ \ (\ell\in\cI).
\end{equation}
\else
\begin{equation}\label{eq:reduced-cost}
\begin{gathered}
S(y)\coleq C-\cL^*(y),\\
S_{ij}(y)=C_{ij}-\alpha_i-\beta_j-\cA^*(w)_{ij} \;,\ \ S_\ell(y)=-w_\ell\ \ (\ell\in\cI).
\end{gathered}
\end{equation}
\fi

\medskip
\par\noindent\tb{Dual problem and residuals.}
Let $\Theta\in\R^\cN$ be the dual variable of the bound
constraints $x\leq U$. The variable $\Theta$ vanishes outside the set $\cB$ of bounded components, and with the convention $0\cdot(+\infty)=0$ we have
$\inprod U\Theta=\sum_{\ell\in\cB}U_\ell\Theta_\ell$. The dual problem of~\eqref{eq:standard} is
\begin{equation}\label{eq:dual}
\max\big\{q^\top y-\inprod U\Theta\;\big|\;
S(y)+\Theta\geq0,\
\Theta\geq0,\ \Theta_{\cN\setminus\cB}=0\big\}.
\end{equation}
On $\cI$, where $\Theta$ vanishes, the constraint $S(y)+\Theta\geq0$ is the sign condition $w_\cI\leq0$ of the inequality side constraints.

A primal--dual point $(x,(y,\Theta))$ is called a KKT solution
of~\eqref{eq:standard} if $x$ is feasible for~\eqref{eq:standard},
$(y,\Theta)$ is feasible for~\eqref{eq:dual}, and
\begin{equation}\label{eq:complementarity}
x\odot(S(y)+\Theta)=0,\qquad \Theta_\cB\odot(U-x)_\cB=0.
\end{equation}
Based on the KKT conditions~\eqref{eq:complementarity}, we measure the accuracy of an approximate primal--dual point
$(P,(y,\Theta))$ of~\eqref{eq:lcot} by the 
relative KKT residual. If $\Theta$ is not available, we
set $\Theta\coleq S(y)^-$ on $\cB$ and $\Theta\coleq0$ outside $\cB$. Let $p\coleq\inprod CP$ and $d\coleq q^\top y-\inprod U\Theta$. The relative
primal infeasibility, relative dual infeasibility and relative
primal--dual gap are 
\ifwide
\begin{align}
\eta_{\rm p}&\coleq\max\Big\{\frac{\|(Pe_n-a,P^\top e_m-b)\|}{1+\|(a,b)\|},\ \frac{\|((\cA_\cI(P)-c_\cI)^+,\cA_\cE(P)-c_\cE)\|}{1+\|c\|},\notag\\
&\hphantom{{}\coleq\max\Big\{}\frac{\|P^-\|}{1+\|P\|},\ \frac{\|(P-U)^+_\cB\|}{1+\|U_\cB\|}\Big\},\notag\\
\eta_{\rm d}&\coleq\frac{\max\{\|(S(y)+\Theta)^-_{[m]\times[n]}\|,\ \|(S(y)^-_\cI,\Theta^-)\|\}}{1+\|C\|},\qquad
\eta_{\rm g}\coleq\frac{|p-d|}{1+|p|+|d|},\label{eq:residuals}
\end{align}
\else
\begin{align}
\eta_{\rm p}&\coleq\max\Big\{\frac{\|(Pe_n-a,P^\top e_m-b)\|}{1+\|(a,b)\|},\ \frac{\|((\cA_\cI(P)-c_\cI)^+,\cA_\cE(P)-c_\cE)\|}{1+\|c\|},\notag\\
&\hphantom{{}\coleq\max\Big\{}\frac{\|P^-\|}{1+\|P\|},\ \frac{\|(P-U)^+_\cB\|}{1+\|U_\cB\|}\Big\},\notag\\
\eta_{\rm d}&\coleq\frac{\max\{\|(S(y)+\Theta)^-_{[m]\times[n]}\|,\ \|(S(y)^-_\cI,\Theta^-)\|\}}{1+\|C\|},\qquad
\eta_{\rm g}\coleq\frac{|p-d|}{1+|p|+|d|},\label{eq:residuals}
\end{align}
\fi
and the relative KKT residual is $\eta_{\max}\coleq\max\{\eta_{\rm p},\eta_{\rm d},\eta_{\rm g}\}$.
With $\Theta=S(y)^-$ on $\cB$, we have $(S(y)+\Theta)_\cB=S(y)^+_\cB\geq0$, so
$\eta_{\rm d}$ measures only the negative reduced costs of the unbounded components, which include $w_\cI^+$.

Since the feasible set $\cK$ of~\eqref{eq:standard} is bounded, by LP duality~\cite[Theorems~4.4 and~4.5]{bertsimas1997lp}, if
\eqref{eq:standard} has a feasible point, then~\eqref{eq:standard}
and~\eqref{eq:dual} have optimal solutions with a common optimal value
$f_*$, and the KKT solutions are exactly the pairs of these optimal
solutions.

\subsection{Bound identification}\label{sec:identification}\label{sec:reduced}
Let $\cP_*$ denote the set of optimal solutions of~\eqref{eq:standard}, and
let $\cD_*$ denote the set of $y$ such that $(y,\Theta)$ is a dual optimal
solution of~\eqref{eq:dual} for some $\Theta$. The components of $x$ that take the
same bound in every optimal solution form the sets
\begin{equation}\label{eq:fixed-sets}
\begin{aligned}
\cZ_0&\coleq\big\{\ell\in\cN\;\big|\;x_\ell=0\ \text{for all }x\in\cP_*\big\},\\
\cZ_U&\coleq\big\{\ell\in\cB\;\big|\;x_\ell=U_\ell\ \text{for all }x\in\cP_*\big\}.
\end{aligned}
\end{equation}
A slack index $\ell\in\cI$ lies in $\cZ_0$ if and only if the inequality $\ell$ is active at every optimal solution of~\eqref{eq:lcot}.
The following lemma characterizes these sets by the reduced costs.

\begin{lemma}[Optimal partition]\label{thm:fixable}
Suppose that~\eqref{eq:standard} has a feasible point. Then every $(x,y)\in\operatorname{ri}\cP_*\times\operatorname{ri}\cD_*$ satisfies
\begin{equation*}
\begin{aligned}
\cZ_0&=\{\ell\in\cN\mid S_\ell(y)>0\},\\
\cZ_U&=\{\ell\in\cN\mid S_\ell(y)<0\},\\
\cN\setminus(\cZ_0\cup\cZ_U)
&=\{\ell\in\cN\mid 0<x_\ell<U_\ell\}.
\end{aligned}
\end{equation*}
\end{lemma}

Lemma~\ref{thm:fixable} is the optimal partition
theorem~\cite{goldman1956theory,roos2006interior} applied to~\eqref{eq:standard},
with the bounds $x_\cB\leq U_\cB$ written as equations in the nonnegative variables $U_\cB-x_\cB$. It suggests fixing components by the signs of
their reduced costs at the approximate dual solution of the full phase.

For a threshold $\zeta>0$, a fraction
$\delta\in(0,\frac12)$ and a point $(x,y)$, let
\begin{equation}\label{eq:screen}
\begin{aligned}
\widehat\cZ_0(x,y)&\coleq\big\{\ell\in\cN\;\big|\;S_\ell(y)>\zeta,\ x_\ell<\delta U_\ell\big\},\\
\widehat\cZ_U(x,y)&\coleq\big\{\ell\in\cB\;\big|\;S_\ell(y)<-\zeta,\ x_\ell>(1-\delta)U_\ell\big\},
\end{aligned}
\end{equation}
where $x_\ell<\delta U_\ell$ holds for every unbounded component, so that only the sign test applies to these components, in particular to the slacks.

The full phase stops when the identification has settled. For a full
step $k$, let
\begin{equation*}
\chi_k\coleq1-\frac{\big|\big(\widehat\cZ_0(x^{k+1},y^{k+1})\cup\widehat\cZ_U(x^{k+1},y^{k+1})\big)\cap([m]\times[n])\big|}{mn}
\end{equation*}
be the fraction of entries that~\eqref{eq:screen} does not fix at
$(x^{k+1},y^{k+1})$. By Theorem~\ref{thm:rate}(i), for exact steps with
$\sum_k1/\rho_k=\infty$, the reduced costs of the components in $\cZ_0$ and $\cZ_U$
eventually have the signs of their bounds. Hence $\chi_k$ is expected to
decrease and then to level off. The full phase stops at the first step that satisfies
the switching rule
\begin{equation}\label{eq:gate}
\chi_k\leq0.3,\qquad\text{or}\qquad
\eta^k\leq10^{-5},\qquad\text{or}\qquad
\chi_k>0.95\,\chi_{k-5}\ (k\geq5),
\end{equation}
where $\eta^k$ is the relative KKT residual~\eqref{eq:residuals} at
$(P^{k+1},y^{k+1})$.

Let $(\widetilde x,\widetilde y)$ be the point returned by the full phase.
Let $\cN_0\subseteq\widehat\cZ_0(\widetilde x,\widetilde y)$ and
$\cN_U\subseteq\widehat\cZ_U(\widetilde x,\widetilde y)$ be the components actually
fixed at zero and at their upper bounds, respectively, after removing
the entries listed in Section~\ref{sec:initial-free-set}. The free set is
\begin{equation}\label{eq:config-init}
\cR\coleq\cN\setminus(\cN_0\cup\cN_U).
\end{equation}

The partition $(\cR,\cN_0,\cN_U)$ is a configuration in the following sense.

\begin{definition}[Configuration]\label{def:configuration}
A configuration is a partition $\cN=\cR\cup\cN_0\cup\cN_U$ with
$\cN_U\subseteq\cB$. It is consistent if some optimal solution $x_*$
of~\eqref{eq:standard} satisfies $(x_*)_{\cN_0}=0$ and $(x_*)_{\cN_U}=U_{\cN_U}$.
\end{definition}

By~\eqref{eq:fixed-sets}, every configuration with
$\cN_0\subseteq\cZ_0$ and $\cN_U\subseteq\cZ_U$ is consistent.
For a configuration $(\cR,\cN_0,\cN_U)$, we fix the components of $\cN_U$ at their bounds and define
\begin{equation}\label{eq:reduced-rhs}
\hat q=(\hat a,\hat b,\hat c)\coleq q-\cL(\bar U),\qquad
\bar U_\ell\coleq\begin{cases}U_\ell,&\ell\in\cN_U,\\0,&\text{otherwise},\end{cases}
\end{equation}
where $\hat q$ is partitioned as $q=(a,b,c)$. For $x_\cR\in\R^\cR$, let $E(x_\cR)\in\R^\cN$ be the vector that equals $x_\cR$ on
$\cR$ and vanishes elsewhere, and let $\bar x\coleq E(x_\cR)+\bar U$ be the
assembled vector, with the parts $\bar P$ and $\bar s$. Then the reduced problem is
\begin{equation}\label{eq:reduced}
f_\cR\coleq\min\big\{\inprod{C_\cR}{x_\cR}\;\big|\;\cL(E(x_\cR))=\hat q,\ 0\leq x_\cR\leq U_\cR\big\}.
\end{equation}
It is problem~\eqref{eq:standard} in the variables $x_\cR$, with the
right-hand side $\hat q$, and a slack in $\cN_0$ is fixed at zero, so its inequality becomes an equality. We write $\phi_\cR$ for
the kernel obtained by summing only the terms indexed by $\cR$.
If the reduced problem satisfies Assumption~\ref{ass:interior}, then the results and solvers of this paper apply to it with $(q,\cN)$ replaced by $(\hat q,\cR)$. The proof of the next proposition is given in Appendix~\ref{sec:proofs-method}.

\begin{proposition}[Reduced problems]\label{prop:reduced}
Let the configuration $(\cR,\cN_0,\cN_U)$ be consistent. Then
$f_*=f_\cR+\inprod{C}{\bar U}$, and the assembled vector $\bar x$ of
every optimal solution $x_\cR$ of~\eqref{eq:reduced} is an optimal
solution of~\eqref{eq:standard}.
\end{proposition}

\begin{figure}[!htbp]
\centering
\includegraphics[width=0.95\textwidth]{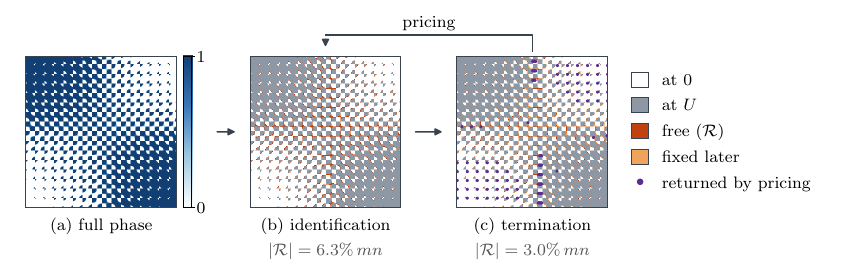}
\caption{Bound identification on a small capacity-constrained OT problem.
(a) $P_{ij}/U_{ij}$ after the full phase. (b) Partition after the
identification. (c) Partition at termination of \ours{}. Light orange marks entries that
were free after identification and were fixed later by the shrinking step in Section~\ref{sec:complete}. 
Dots mark entries released by pricing.}\label{fig:framework}
\end{figure}

Figure~\ref{fig:framework} illustrates the identification on a small
instance. All entries remain free during the full phase.

\subsection{Residual evaluation}\label{sec:certification}
Since the identification uses the approximate point $\widetilde x$, the
configuration need not be consistent. The following proposition shows
that the residuals of~\eqref{eq:lcot} at the assembled matrix differ from
those of~\eqref{eq:reduced} only through the reduced costs of the fixed
components. Its proof is given in Appendix~\ref{sec:proofs-method}.

\begin{proposition}[Residuals of the original problem]\label{prop:certificate}
Let $(\cR,\cN_0,\cN_U)$ be a configuration,  $0\leq x_\cR\leq U_\cR$
and $y\in\R^{m+n+r}$. Let $S\coleq S(y)$ be the reduced costs~\eqref{eq:reduced-cost},  $\Theta\coleq S^-$ on $\cB$ and
$\Theta\coleq0$ outside $\cB$, and define the violation of the fixed
components
\begin{equation}\label{eq:violation}
\omega(y)\coleq\sum_{\ell\in\cN_0\cap\cB}U_\ell S_\ell^-+\sum_{\ell\in\cN_U}U_\ell S_\ell^+.
\end{equation}
Then the following statements hold.
\begin{enumerate}[label=(\roman*),leftmargin=*]
\item (Primal residuals.) The constraint residuals and the inequality violations satisfy
\begin{equation*}
\cL(\bar x)-q=\cL(E(x_\cR))-\hat q,\qquad (\cA_\cI(\bar P)-c_\cI)^+\leq(\cA_\cI(\bar P)+\bar s-c_\cI)^+.
\end{equation*}
\item (Dual infeasibility.) The negative reduced costs of the unbounded components satisfy
\begin{equation*}
\|S^-_{\cN\setminus\cB}\|^2=\|S^-_{\cR\setminus\cB}\|^2+\|S^-_{\cN_0\setminus\cB}\|^2.
\end{equation*}
\item (Duality gap.) The primal--dual gap satisfies
\ifwide
\begin{equation}\label{eq:certgap}
\inprod C{\bar P}-\big(q^\top y-\inprod U\Theta\big)
=\inprod{C_\cR}{x_\cR}-\Big(\hat q^\top y-\sum_{\ell\in\cR\cap\cB}U_\ell S_\ell^-\Big)+\omega(y).
\end{equation}
\else
\begin{equation}\label{eq:certgap}
\begin{aligned}
&\inprod C{\bar P}-\big(q^\top y-\inprod U\Theta\big)\\
&\quad=\inprod{C_\cR}{x_\cR}-\Big(\hat q^\top y-\sum_{\ell\in\cR\cap\cB}U_\ell S_\ell^-\Big)+\omega(y).
\end{aligned}
\end{equation}
\fi
\end{enumerate}
\end{proposition}

\medskip
The additional terms are $S^-_{\cN_0\setminus\cB}$ in~(ii) and $\omega(y)$
in~(iii). They come from the fixed components whose reduced costs have the
sign opposite to their bounds,
\begin{equation}\label{eq:pricing}
\cV\coleq\{\ell\in\cN_0\mid S_\ell<0\}\cup\{\ell\in\cN_U\mid S_\ell>0\},
\end{equation}
which includes the fixed slacks with $w_\ell>0$. Since $U>0$, these terms vanish if and only if $\cV=\emptyset$. Hence, if $\cV=\emptyset$,
the dual infeasibility and
the primal--dual gap of~\eqref{eq:lcot} at $(\bar P,(y,\Theta))$ equal
those of~\eqref{eq:reduced} at $(x_\cR,y)$ before normalization, and the primal infeasibility is at most that of~\eqref{eq:reduced}. After
each step of the reduced phase, Algorithm~\ref{alg:main} evaluates the residuals
of~\eqref{eq:lcot} at $\bar P$, and the additional terms require one pass
over the fixed entries.

\subsection{Changes of the configuration}\label{sec:complete}
The pass over the fixed entries that evaluates the residuals also
performs the following changes of the configuration.
\begin{enumerate}[label=(\alph*),leftmargin=*]
\item (Pricing.) As in column generation~\cite{dantzig1960decomposition,gilmore1961cutting,lubbecke2005selected}, the components of $\cV$ are moved from $\cN_0$ and $\cN_U$ to $\cR$, and the proximal
parameter $\rho_{k+1}$ set in line~\ref{alg:line-rho} of Algorithm~\ref{alg:main} is increased if necessary so that the exponents $|S_\ell|/\rho_{k+1}$ of the released components
in~\eqref{eq:step-primal} stay bounded by a fixed constant.
\item (Row and column repair.) If the marginal constraint of a row $i$ in~\eqref{eq:reduced} has no solution with $0<x_\cR<U_\cR$, that is, $\hat a_i\leq0$ or $\hat a_i\geq\sum_{j:(i,j)\in\cR}U_{ij}$, then
the fixed entries of row $i$ with the smallest $|S_{ij}|$ become free.
The columns are treated in the same way with $\hat b_j$.
\item (Shrinking.) Free components that were not released by pricing and
whose reduced costs and values satisfy a test of the
form~\eqref{eq:screen} with tighter thresholds are fixed again. The shrinking is applied in
finitely many steps.
\end{enumerate}

The pricing and the row and column repair are called repairs. Every
repair moves at least one component into $\cR$: the pricing changes the
configuration only when $\cV\neq\emptyset$, and a row needs this repair only if it contains a fixed entry, since a row whose
entries are all free has $\hat a_i=a_i\in(0,\sum_jU_{ij})$ by
Assumption~\ref{ass:interior}, and similarly for the columns. A component
that becomes free in a repair
enters $\cR$ with a prescribed value strictly between its bounds. Hence the point $x^k_\cR$ of every step of the reduced phase satisfies $0<x^k_\cR<U_\cR$.

\subsection{The algorithm}\label{sec:algorithm}
Algorithm~\ref{alg:main} summarizes the method, with one counter $k$ for the steps of both phases. The full phase updates $\rho_k$ as in Section~\ref{sec:early}. The reduced phase decreases $\rho_k$ geometrically, by the factor $\theta_1$ if Algorithm~\ref{alg:newton} stops within two Newton steps and by $\theta_2$ otherwise (line~\ref{alg:line-rho}), and pricing may increase it (Section~\ref{sec:complete}).

\begin{algorithm}[!htbp]
\caption{\ours{} for solving~\eqref{eq:lcot}}\label{alg:main}
\begin{algorithmic}[1]
\Require $0<x^0<U$, $\rho_0>0$, ${\rm tol}>0$, $0<\theta_1<\theta_2<1$, $\zeta>0$ and $\delta\in(0,\frac12)$
\Ensure an approximate solution $(\bar P,y)$ of~\eqref{eq:lcot} with $\eta_{\max}\leq{\rm tol}$
\State $y^0\leftarrow0$.
\algphase{Full phase}
\For{$k=0,1,\dots$}
  \State Obtain $(x^{k+1},y^{k+1})$ by Algorithm~\ref{alg:early}, and update $\rho_{k+1}$ as in Section~\ref{sec:early}.
  \State \algIf{\eqref{eq:gate} holds}{$\tilde k\leftarrow k$, $(\widetilde x,\widetilde y)\leftarrow(x^{k+1},y^{k+1})$ and \algBreak.}
\EndFor
\algphase{Identification}
\State Form $(\cN_0,\cN_U)$ at $(\widetilde x,\widetilde y)$ as in Section~\ref{sec:initial-free-set}, and set $\cR\leftarrow\cN\setminus(\cN_0\cup\cN_U)$.
\algphase{Reduced phase}
\For{$k=\tilde k+1,\tilde k+2,\dots$}
  \State Obtain $(x^{k+1}_\cR,y^{k+1})$ by Algorithm~\ref{alg:newton}, and set $\bar x^{k+1}\leftarrow E(x^{k+1}_\cR)+\bar U$.
  \State \algIf{$\eta_{\max}\leq{\rm tol}$ in~\eqref{eq:residuals} at $(\bar P^{k+1},y^{k+1})$}{\Return $(\bar P^{k+1},y^{k+1})$.}\label{alg:line-stop}
  \State $\rho_{k+1}\leftarrow\theta_1\rho_k$ if at most two Newton steps were used, and $\rho_{k+1}\leftarrow\theta_2\rho_k$ otherwise.\label{alg:line-rho}
  \State Update $(\cR,\cN_0,\cN_U)$ and $\rho_{k+1}$ by the changes (a)--(c) of Section~\ref{sec:complete}.
\EndFor
\end{algorithmic}
\end{algorithm}

\section{Solving the proximal subproblems}\label{sec:implementation}\label{sec:impl-inner}
In this section, we describe how Algorithm~\ref{alg:main} solves its
proximal steps through their dual problems, by one block coordinate cycle
in the full phase and by a Newton-CG method on the free set $\cR$ in the
reduced phase. The two inner solvers and their rules are the same for all problems.

\subsection{Dual problem of a proximal step}\label{sec:step}\label{sec:dual}
For $0<x^k<U$ and $\rho_k>0$, we derive the dual problem of~\eqref{eq:bppa} from its Lagrangian
\begin{equation}\label{eq:lagrangian}
\Psi_k(x,y)\coleq\inprod Cx+\rho_kD_{\phi}(x,x^k)-\inprod{y}{\cL(x)-q}
\end{equation}
for $y=(\alpha,\beta,w)\in\R^m\times\R^n\times\R^r$.
Let $G^k\coleq\nabla\phi(x^k)$, and let $X_k(y)$ denote the primal point recovered from a multiplier $y$
in subproblem $k$, given in~\eqref{eq:step-primal} below. For fixed $y$, the
Lagrangian~\eqref{eq:lagrangian} is minimized at the point $x$ with
\begin{equation*}
C+\rho_k(\nabla\phi(x)-G^k)-\cL^*(y)=0.
\end{equation*}
Let $\phi^*$ denote the convex conjugate of $\phi$, given by~\eqref{eq:conjugate} below. Since $\nabla\phi$ is a bijection from $\{x\mid0<x<U\}$ onto
$\R^\cN$ with inverse $\nabla\phi^*$, this point is
\begin{equation}\label{eq:step-primal}
\begin{aligned}
X_k(y)&\coleq\nabla\phi^*\big(G^k-S(y)/\rho_k\big),\\
X_k(y)_\ell&=\begin{cases}
U_\ell\big/\big[1+\exp\big(S_\ell(y)/\rho_k-G^k_\ell\big)\big],&\ell\in\cB,\\[3pt]
\exp\big(G^k_\ell-S_\ell(y)/\rho_k\big),&\ell\in\cN\setminus\cB,
\end{cases}
\end{aligned}
\end{equation}
so that $X_k(y)_\ell=s^k_\ell e^{w_\ell/\rho_k}$ for $\ell\in\cI$. Substituting this point
into~\eqref{eq:lagrangian} gives the dual problem of~\eqref{eq:bppa},
\begin{equation}\label{eq:step-dual}
\min_{y\in\R^{m+n+r}}\Big\{\Phi_k(y)\coleq\rho_k\,\phi^*\big(G^k-S(y)/\rho_k\big)-q^\top y\Big\},
\end{equation}
where
\begin{equation}\label{eq:conjugate}
\phi^*(G)=\sum_{\ell\in\cB}U_\ell\log\big((1+e^{G_\ell})/U_\ell\big)+\sum_{\ell\in\cN\setminus\cB}e^{G_\ell}.
\end{equation}
The optimality conditions of~\eqref{eq:step-dual} are $\cL(X_k(y))=q$, that is, the system
\ifwide
\begin{equation}\label{eq:step-system}
X_k(y)e_n=a,\quad X_k(y)^\top e_m=b,\quad \cA_\cE\big(X_k(y)\big)=c_\cE,\quad
\cA_\cI\big(X_k(y)\big)+X_k(y)_\cI=c_\cI,
\end{equation}
\else
\begin{equation}\label{eq:step-system}
\begin{aligned}
&X_k(y)e_n=a,\qquad X_k(y)^\top e_m=b,\\
&\cA_\cE\big(X_k(y)\big)=c_\cE,\qquad\cA_\cI\big(X_k(y)\big)+X_k(y)_\cI=c_\cI,
\end{aligned}
\end{equation}
\fi
where $X_k(y)e_n$, $X_k(y)^\top e_m$ and $\cA(X_k(y))$ act on the matrix part of $X_k(y)$.
Define the weight function
\begin{equation}\label{eq:weights}
H(x)_\ell\coleq\begin{cases}
x_\ell(1-x_\ell/U_\ell),&\ell\in\cB,\\
x_\ell,&\ell\in\cN\setminus\cB,
\end{cases}
\end{equation}
and write $H_k(y)\coleq H(X_k(y))$. The proof of the next proposition is given in Appendix~\ref{sec:proofs-method}.

\begin{proposition}[Dual form of the proximal step]\label{prop:step-dual}
\begin{enumerate}[label=(\roman*),leftmargin=*]
\item (Derivatives.) The function $\Phi_k$ in \eqref{eq:step-dual} is smooth and convex, with
\begin{equation}\label{eq:step-derivatives}
\nabla\Phi_k(y)=\cL\big(X_k(y)\big)-q,\qquad
\nabla^2\Phi_k(y)[u]=\rho_k^{-1}\cL\big(H_k(y)\odot\cL^*(u)\big),
\end{equation}
with $H_k(y)$ in~\eqref{eq:weights}.
\item (Primal step.) If $y^{k+1}$ solves~\eqref{eq:step-system}, then
$x^{k+1}=X_k(y^{k+1})$ and
\begin{equation}\label{eq:mirror-update}
\nabla\phi(x^{k+1})=\nabla\phi(x^k)-S(y^{k+1})/\rho_k.
\end{equation}
\item (Existence.) If Assumption~\ref{ass:interior} holds, then~\eqref{eq:step-system} has a solution.
\end{enumerate}
\end{proposition}

\subsection{\texorpdfstring{Steps of the full phase}{Steps of the full phase}}\label{sec:early}
\begingroup%
Each step of the full phase computes $y^{k+1}$ approximately by one block coordinate cycle on~\eqref{eq:step-dual} over the two blocks $(\alpha,\beta)$ and $w$, instead of solving~\eqref{eq:step-dual} to high accuracy.
By~\eqref{eq:step-derivatives}, the partial derivatives of $\Phi_k$ are
the residuals of the corresponding constraints, so the minimization over
each variable reduces to a root of a monotone function of one variable.
At the current point $y=(\alpha,\beta,w)$, these roots are the solutions of the equations
\begin{equation}\label{eq:block-roots}
\begin{aligned}
&\text{(row roots)}&\quad&\textstyle\sum_jX_k(y)_{ij}=a_i\ \text{ in }\alpha_i,&\quad& i\in[m],\\
&\text{(column roots)}&&\textstyle\sum_iX_k(y)_{ij}=b_j\ \text{ in }\beta_j,&& j\in[n],\\
&\text{(side roots)}&&\cA(X_k(y))_\ell=c_\ell\ \text{ in }w_\ell,&& \ell\in\cE,\\
&&&\cA(X_k(y))_\ell+X_k(y)_\ell=c_\ell\ \text{ in }w_\ell,&& \ell\in\cI.
\end{aligned}
\end{equation}
The row roots and the column roots are each independent of one
another. The side roots are independent when the side
constraints have disjoint supports, as for a single dense constraint or
one constraint for each row, and are otherwise computed cyclically. If
row $i$ has no bounded entries, the row root is the normalization
\begin{equation*}
\alpha_i\leftarrow\alpha_i+\rho_k\log\Big(a_i\Big/\textstyle\sum_jX_k(y)_{ij}\Big),
\end{equation*}
and the column root is analogous. The minimization over
$(\alpha,\beta)$ is computed approximately by sweeps, each of which
updates all rows and then all columns by their roots, and the
minimization over $w$ by one update of the side roots.
The sweeps
start from $y^k$ and stop at
a tolerance $\varepsilon_k$ that decreases with the residuals of
the previous step.
Algorithm~\ref{alg:early} states one step of the full phase.

\begin{algorithm}[!htbp]
\caption{Step $k$ of the full phase}\label{alg:early}
\begin{algorithmic}[1]
\Require $0<x^k<U$, $y^k=(\alpha^k,\beta^k,w^k)$, $\rho_k>0$ and $\varepsilon_k>0$
\Ensure $(x^{k+1},y^{k+1})$
\State $(\alpha,\beta,w)\leftarrow(\alpha^k,\beta^k,w^k)$.
\While{the relative residual of the marginal constraints exceeds $\varepsilon_k$}
  \State Update $\alpha$ by the row roots of~\eqref{eq:block-roots}.
  \State Update $\beta$ by the column roots of~\eqref{eq:block-roots}.
\EndWhile
\State Update $w$ by the side roots of~\eqref{eq:block-roots}.
\State $y^{k+1}\leftarrow(\alpha,\beta,w)$ and $x^{k+1}\leftarrow X_k(y^{k+1})$.
\end{algorithmic}
\end{algorithm}

\endgroup
After the cycle, the error of the step is mainly the residual of the
marginal constraints. By~\eqref{eq:step-derivatives}, this residual is
of the order of $\rho_k^{-1}\|\Delta w\|$ for a change $\Delta w$ of the
side variables, so one cycle per step suffices only while $\rho_k$ stays
bounded away from zero. Hence, after every step of the full phase, the balance rule
multiplies or divides $\rho_k$ by a constant factor, within a fixed
range, when the primal and dual residuals differ by more than a
constant factor, so that both residuals decrease together. By~\eqref{eq:step-primal}, every step $j$ of the full phase
satisfies $\nabla\phi(x^{j+1})=\nabla\phi(x^j)-S(y^{j+1})/\rho_j$ even when $y^{j+1}$ is inexact, and
summing over $j<k$ gives
\begin{equation}\label{eq:mirror-state}
\nabla\phi(x^k)=\nabla\phi(x^0)-\tau_kC+\cL^*(\bar y^k),
\end{equation}
with ${\tau_k\coleq\sum_{j<k}1/\rho_j}$ and
$\bar y^k\coleq\sum_{j<k}y^{j+1}/\rho_j$.
Hence the iterates $x^k=(P^k,s^k)$ are stored by the dual vectors $\bar y^k$, and each pass reads
the entries of $C$ and of the side matrices once. For OT without side constraints and bounds, a related
splitting method with entropic subproblems is studied
in~\cite{hou2026otbadmm}. On two $L\times L$ grids with separable cost
and side matrices, such as the Manhattan and squared Euclidean costs,
and with $P^0=ab^\top$, let $\bar w^k$ be the last block of $\bar y^k$. Then the matrix $\tau_kC-\cA^*(\bar w^k)$ in~\eqref{eq:mirror-state} is a sum of
terms in each grid coordinate. Without bounded entries, $P^k$ is then a
diagonal scaling of a Kronecker product of two $L\times L$ matrices, and
each matrix--vector product requires $\mathcal O(L^3)$ instead of
$\mathcal O(L^4)$ operations~\cite[Section~4.2]{hou2026otbadmm}.

\begin{samepage}
\subsection{Initializing the free set}\label{sec:initial-free-set}
The screening sets $\widehat\cZ_0(\widetilde x,\widetilde y)$ and $\widehat\cZ_U(\widetilde x,\widetilde y)$ may fix too many components, for instance all entries of a row, and then the reduced problem~\eqref{eq:reduced} is infeasible. Hence $\cN_0$ and $\cN_U$ are obtained from these two sets by removing the following entries, so that every constraint of~\eqref{eq:reduced} keeps free entries that can satisfy it:
\begin{enumerate}[label=(\alph*),leftmargin=*,itemsep=1pt,topsep=3pt]
\item One entry with the smallest absolute reduced cost at $\widetilde y$ in each column,
and two such entries in each row. These entries keep every marginal constraint free, and their fixing is the least certain since their reduced costs are closest to zero. If a row has a row-wise
side constraint, its entries are selected separately within the positive,
zero and negative coefficient groups.
\item For each dense inequality $\ell\in\cI$, the eight entries
with the smallest coefficients $(A_\ell)_{ij}$ in each row and column,
along which $\inprod{A_\ell}{P}$ decreases, and the eight largest entries in each row of a matrix
$P^\ell\in\Pi(a,b)$ satisfying $\inprod{A_\ell}{P^\ell}\leq c_\ell$.
\end{enumerate}
We compute $P^\ell$ by Sinkhorn iterations for the entropic OT problem with cost $A_\ell$, decreasing the regularization parameter until $\inprod{A_\ell}{P^\ell}\leq c_\ell$. Since $P^\ell$ satisfies the inequality $\ell$, keeping its largest entries free lets the reduced problem contain transport matrices close to $P^\ell$.
The free set is then given by~\eqref{eq:config-init}.
\end{samepage}

\subsection{\texorpdfstring{Steps of the reduced phase}{Steps of the reduced phase}}\label{sec:reduced-steps}
\begingroup%
A step of the reduced phase applies a Newton-CG method, whose linear systems are
solved by the preconditioned conjugate gradient (PCG) method, to the dual
problem~\eqref{eq:step-dual} of the reduced problem in~\eqref{eq:reduced}. In this
problem, $\Phi_k$ uses the kernel $\phi_\cR$ and the right-hand side
$\hat q$, and its primal variables are the free components, including the free slacks. We store $G^k_\cR=\nabla\phi_\cR(x^k_\cR)$ and recover only the
free components by
\begin{equation}\label{eq:reduced-recovery}
X_{k,\cR}(y)=\nabla\phi_\cR^*
 \big(G^k_\cR-S_\cR(y)/\rho_k\big).
\end{equation}
This requires one pass over $\cR$.
The step stops once the relative
residual of~\eqref{eq:step-system} for~\eqref{eq:reduced}, normalized as
in~\eqref{eq:residuals}, is at most $\varepsilon_k$,
where the tolerance $\varepsilon_k$ decreases with the smallest relative KKT
residual observed so far. 
\endgroup

\medskip
\par\noindent\tb{Newton system.}
Let $H\coleq H(E(X_{k,\cR}(y)))$, which vanishes outside $\cR$.
By~\eqref{eq:step-derivatives}, $\nabla\Phi_k(y)=\cL(E(X_{k,\cR}(y)))-\hat q$ and the
Newton direction $\Delta y=(\Delta\alpha,\Delta\beta,\Delta w)$ solves
\begin{equation}\label{eq:newton-system}
\cL\big(H\odot\cL^*(\Delta y)\big)=-\rho_k\nabla\Phi_k(y).
\end{equation}
The Hessian is singular along the directions $u$ with
$\cL^*(u)_\cR=0$, such as $u=(e_m,-e_n,0)$ and the direction of the multiplier $w_\ell$ of a side constraint $\ell$ without free components, along which
$\Phi_k$ is constant. Hence $y$ and the right-hand side
of~\eqref{eq:newton-system} are projected onto the orthogonal complement
of these directions.

\medskip
\par\noindent\tb{Row elimination.}
For each row $i$ of $P$, let $\ell_i$ denote its row-wise side constraint,
whose coefficient matrix $A_{\ell_i}$ has $i$-th row $g^{\ell_i}\in\R^n$. Let $\cQ\subseteq[r]$
index the dense side constraints. The local variables of row $i$ are
$\alpha_i$ and $w_{\ell_i}$, or only $\alpha_i$ if row $i$ has no
row-wise side constraint, and the global variables are $\beta$ and
$w_\cQ$. The Hessian couples the local
variables of row $i$ only with each other and with the global variables,
and its block for the local variables of row $i$ is
\begin{equation}\label{eq:local-blocks}
D_i\coleq\sum_{j\in [n]}H_{ij}\begin{pmatrix}1&g_j\\g_j&g_j^2\end{pmatrix},
\end{equation}
with $g=g^{\ell_i}$, or $D_i\coleq\sum_{j\in[n]}H_{ij}$ when there is no row-wise side constraint.
This $1\times1$ or $2\times2$ matrix is made nonsingular by adding
a small positive diagonal matrix. Eliminating the local variables in
closed form gives a symmetric Schur complement $M$ in $(\beta,w_\cQ)$ and a
right-hand side $r_{\rm S}$, so that the global components
$(\Delta\beta,\Delta w_\cQ)$ solve $M(\Delta\beta,\Delta w_\cQ)=r_{\rm S}$,
and the local components follow by back substitution with $D_i^{-1}$. If $\ell_i\in\cR\cap\cI$, the lower right entry of $D_i$ also contains $H_{\ell_i}$, and for each dense inequality $\ell\in\cQ\cap\cR\cap\cI$, the diagonal entry of $M$ for $w_\ell$ also contains $H_\ell$.
The entry $M_{jj'}$ with $j\neq j'$ is nonzero only if some row $i$ has
$(i,j),(i,j')\in\cR$, so the $\beta$-block
of $M$ has the sparsity of the column graph of $\cR$, bordered by the
$|\cQ|$ dense side constraints. Near a basic optimal solution, each row of $\cR$ has few entries,
so $M$ is sparse.

\medskip
\par\noindent\tb{PCG and line search.}
The system $M(\Delta\beta,\Delta w_\cQ)=r_{\rm S}$ is solved by PCG
with the diagonal of $M$ as the preconditioner, which is replaced by a sparse or dense factorization of $M$ when PCG stagnates. Each matrix-vector product with $M$ requires one pass over
$\cR$. The step length $t$ is chosen by the Armijo rule
\begin{equation}\label{eq:armijo}
\Phi_k(y+t\Delta y)\leq\Phi_k(y)+\mu\,t\inprod{\nabla\Phi_k(y)}{\Delta y}
\end{equation}
with a constant $\mu\in(0,1)$. Algorithm~\ref{alg:newton} summarizes a step of the reduced phase.

\begin{algorithm}[!htbp]
\caption{Newton-CG for a step of the reduced phase}\label{alg:newton}
\begin{algorithmic}[1]
\Require $\cR$, $0<x^k_\cR<U_\cR$, $y^k$, $\rho_k>0$, $\varepsilon_k>0$ and $\mu\in(0,1)$
\Ensure $(x^{k+1}_\cR,y^{k+1})$
\State $y\leftarrow y^k$.
\While{the relative residual of~\eqref{eq:step-system} at $y$ exceeds $\varepsilon_k$}
  \State Form $D_i$ by~\eqref{eq:local-blocks} and the Schur complement $M$.
  \State Solve $M(\Delta\beta,\Delta w_\cQ)=r_{\rm S}$ by PCG.
  \State Compute the local components of $\Delta y$ by back substitution.
  \State Choose $t$ by the Armijo rule~\eqref{eq:armijo}.
  \State $y\leftarrow y+t\Delta y$.
\EndWhile
\State $y^{k+1}\leftarrow y$, and recover $x^{k+1}_\cR$ by~\eqref{eq:reduced-recovery}.
\end{algorithmic}
\end{algorithm}

\subsection{Cost and memory}\label{sec:cost}
The full phase and the passes over all $mn$ entries in the
identification~\eqref{eq:screen}, the residual evaluation and the
pricing~\eqref{eq:pricing} are the only operations whose cost grows with
$mn$. Apart from the occasional factorization of $M$, all other computations
require $\mathcal O(|\cR|(1+|\cQ|))$ operations. The
passes over all entries evaluate the reduced costs in blocks of rows, so
the matrix $S$ is not stored, and the memory after the identification
is proportional to $|\cR|$ plus two bits per entry. A pass requires
$\mathcal O(mn(1+|\cQ|))$ operations.

\section{Convergence analysis}\label{sec:convergence}
In this section, we establish the convergence of the BPPA with the
bounded kernel, the identification of the components at their bounds, the convergence
rate of the relative KKT residual and the finite termination
of Algorithm~\ref{alg:main}. The proofs are
given in Appendix~\ref{sec:proofs}.

\subsection{\texorpdfstring{Convergence and identification}{Convergence and identification}}\label{sec:conv-bppa}\label{sec:path}\label{sec:conv-rate}
Problem~\eqref{eq:standard} minimizes $\inprod Cx$ over its bounded feasible set $\cK$, which is nonempty under
Assumption~\ref{ass:interior},
and $\phi$ is an essentially smooth Bregman function with zone
$\{x\mid0<x<U\}$, since it is a separable sum of the Fermi--Dirac
entropy on $(0,U_\ell)$ and the Shannon entropy on $(0,\infty)$. Hence
the convergence results of the BPPA~\cite{chen1993proximal,yang2022bregman}
apply to~\eqref{eq:standard}.

\begin{proposition}[Convergence of the BPPA~{\cite{chen1993proximal}, \cite[Theorems~3.1 and~3.2]{yang2022bregman}}]\label{prop:bppa}
Suppose that Assumption~\ref{ass:interior} holds. Let $0<x^0<U$,
let $\{x^k\}$ be generated by the exact steps~\eqref{eq:bppa} with
$\rho_k>0$, and let $\tau_k$ be as in~\eqref{eq:mirror-state}. Then every optimal
solution $x_*$ of~\eqref{eq:standard} satisfies the following.
\begin{enumerate}[label=(\roman*),leftmargin=*]
\item $\inprod C{x^k}-f_*\leq D_{\phi}(x_*,x^0)/\tau_k$ for every $k\geq1$.
\item $D_{\phi}(x_*,x^k)$ is nonincreasing in $k$.
\item If $\tau_k\to\infty$, then $\{x^k\}$ converges to an optimal solution of~\eqref{eq:standard}.
\end{enumerate}
\end{proposition}

Let $\cZ_0$ and $\cZ_U$ be the sets of components at zero and at their upper bounds in every optimal solution, as in~\eqref{eq:fixed-sets}. For the exact
steps~\eqref{eq:bppa}, let $y^{k+1}$ be the multiplier in
Proposition~\ref{prop:step-dual}(ii)--(iii), and let $\eta^k$ be the
relative KKT residual at $(P^{k+1},y^{k+1})$ as in~\eqref{eq:gate}.

\begin{theorem}[Identification and rate]\label{thm:rate}
Suppose that Assumption~\ref{ass:interior} holds. Let $0<x^0<U$, and
let $\{(x^k,y^k)\}$ be generated by the exact steps~\eqref{eq:bppa} with
$\rho_k>0$ and $\tau_k\to\infty$. Then there exist $k_0$, $M_*>0$ and
$\nu_*>0$ such that every $k\geq k_0$ satisfies the following statements.
\begin{enumerate}[label=(\roman*),leftmargin=*]
\item (Identification of signs.) The reduced costs~\eqref{eq:reduced-cost} satisfy
\begin{equation*}
S_\ell(y^{k+1})>\nu_*\ \ \text{for }\ell\in\cZ_0,\qquad
S_\ell(y^{k+1})<-\nu_*\ \ \text{for }\ell\in\cZ_U.
\end{equation*}
\item (Rate of the residuals.)
\begin{equation}\label{eq:eta-rate}
\eta^k\leq M_*e^{-\nu_*\tau_k}.
\end{equation}
\end{enumerate}
\end{theorem}

For bounded and for geometrically decreasing proximal parameters,
\ifwide
\begin{equation*}
\tau_k\geq k/\bar\rho\ \ \text{if }\rho_j\leq\bar\rho\ \text{for all }j,\qquad
\tau_k=\frac{\bar\theta^{-k}-1}{\rho_0(\bar\theta^{-1}-1)}\ \ \text{if }\rho_j=\rho_0\bar\theta^j\ \text{with }\bar\theta\in(0,1).
\end{equation*}
\else
\begin{equation*}
\begin{aligned}
&\tau_k\geq k/\bar\rho\ \ \text{if }\rho_j\leq\bar\rho\ \text{for all }j,\\
&\tau_k=\frac{\bar\theta^{-k}-1}{\rho_0(\bar\theta^{-1}-1)}\ \ \text{if }\rho_j=\rho_0\bar\theta^j\ \text{with }\bar\theta\in(0,1).
\end{aligned}
\end{equation*}
\fi
Hence, by~\eqref{eq:eta-rate}, $\eta^k$ converges to zero $R$-linearly in
the first case and $R$-superlinearly with $R$-order at least $1/\bar\theta$ in
the second case. For a slack $\ell\in\cZ_0\cap\cI$, part~(i) states $w^{k+1}_\ell<-\nu_*$, so the inequalities active at every optimal solution are identified by the signs of their multipliers. Corollary~\ref{cor:screen} shows that the fixing rule~\eqref{eq:screen} with $\zeta<\nu_*$ eventually returns exactly $\cZ_0$ and $\cZ_U$.

\begin{corollary}[Identification by the fixing rule]\label{cor:screen}
Under the hypotheses of Theorem~\ref{thm:rate}, let $\zeta\in(0,\nu_*)$ and $\delta\in(0,\frac12)$ in~\eqref{eq:screen}. Then every sufficiently large $k$ satisfies
\begin{equation*}
\widehat\cZ_0(x^{k+1},y^{k+1})=\cZ_0,\qquad
\widehat\cZ_U(x^{k+1},y^{k+1})=\cZ_U.
\end{equation*}
\end{corollary}

\begin{remark}[Inexact steps]\label{rem:inexact}
Theorems~\ref{thm:rate} and~\ref{thm:termination} use exact steps for simplicity, whereas the steps of Algorithm~\ref{alg:main} are inexact. If their errors
satisfy the error criterion of the inexact BPPA
in~\cite{yang2022bregman}, then an
objective bound of order $1/\tau_k$ holds at feasible auxiliary points,
and the objective values converge for summable errors.
If~\eqref{eq:reduced} satisfies Assumption~\ref{ass:interior}, then the level sets of $\Phi_k$ are bounded up to the null directions of the Hessian, which the projection in Section~\ref{sec:reduced-steps} removes. Since PCG starts from zero and the blocks $D_i$ are regularized, the directions of Algorithm~\ref{alg:newton} are then gradient related, and the Armijo rule~\eqref{eq:armijo} gives $\nabla\Phi_k(y)\to0$~\cite[Section~1.2]{bertsekas2016nonlinear}. Hence each step of the reduced phase stops after finitely many iterations. Similarly, for fixed $w$, the loop of Algorithm~\ref{alg:early} is an exact two-block coordinate minimization of $\Phi_k$ in $(\alpha,\beta)$, so its marginal residual tends to zero~\cite{grippo2000convergence}.
In all cases, the stopping test of Algorithm~\ref{alg:main} evaluates
the residuals of~\eqref{eq:lcot}, so the accuracy of its output does not
depend on the step errors.
\end{remark}

\subsection{Finite termination of \texorpdfstring{Algorithm~\ref{alg:main}}{Algorithm 1}}\label{sec:termination}\label{sec:practical}
Algorithm~\ref{alg:main} does not apply the BPPA to~\eqref{eq:standard} itself. To exploit the sparsity of the optimal solutions, its reduced phase applies the BPPA steps to the reduced problem~\eqref{eq:reduced}, which has the same form as~\eqref{eq:standard}, so the results of Section~\ref{sec:conv-bppa} apply to it whenever it satisfies Assumption~\ref{ass:interior}. The following theorem shows that the fixing, the repairs and the pricing do not prevent Algorithm~\ref{alg:main} from reaching the required accuracy for~\eqref{eq:lcot}.

\begin{theorem}[Finite termination]\label{thm:termination}
Suppose that problem~\eqref{eq:standard} and the reduced problem~\eqref{eq:reduced} of every configuration of Algorithm~\ref{alg:main} satisfy Assumption~\ref{ass:interior}, and that the
steps of the reduced phase of Algorithm~\ref{alg:main} are exact. Let ${\rm tol}>0$, and let $(\widetilde x,\widetilde y)$ be
any point returned by the full phase. Then the following statements hold.
\begin{enumerate}[label=(\roman*),leftmargin=*]
\item (Termination and accuracy.) The configuration changes finitely often, and Algorithm~\ref{alg:main} stops under its last configuration after
finitely many steps. The relative KKT residual of~\eqref{eq:lcot} at
its output $(\bar P,y)$, with $\Theta$ as in Section~\ref{sec:bppa}, is at most ${\rm tol}$.
\item (Number of changes.) Without shrinking, Algorithm~\ref{alg:main}
performs at most $|\cN_0\cup\cN_U|$ repairs, where $\cN_0$ and $\cN_U$ are formed in the
identification step of Algorithm~\ref{alg:main}.
\item (Number of steps.) As ${\rm tol}\to0$, the number of steps under the last configuration is $O(\log_{1/\theta_2}\log(1/{\rm tol}))$.
\end{enumerate}
\end{theorem}

Apart from Assumption~\ref{ass:interior} for the reduced problems, Theorem~\ref{thm:termination} does not use the accuracy of the full phase or the correctness of the identification~\eqref{eq:screen}. These
affect the running time and the returned point, but not the termination.

\section{Numerical experiments}\label{sec:numerical}
We evaluate the computational time, memory requirements and solution
accuracy of \ours{} on CPU and GPU platforms.
The test problems are eight problems from the literature and three
combinations of their constraints. We use two accuracy tiers, ``M'' with
the tolerance ${\rm tol}=10^{-5}$ and ``H'' with ${\rm tol}=10^{-8}$ on the
maximal relative KKT residual $\eta_{\max}$ defined in~\eqref{eq:residuals}.

\subsection{Implementation and platforms}\label{sec:num-impl}\label{sec:impl-details}
\par\noindent\tb{Implementation.}\label{sec:impl-dup}\label{sec:grids}\label{sec:impl-tech}\label{sec:impl-reduced}
The cost is scaled so that $\|C\|_\infty=1$, and the initial point is
$P^0=ab^\top$, which satisfies $0<P^0<U$ for all test problems of
Section~\ref{sec:num-problems}. Before Algorithm~\ref{alg:main}, identical
rows and identical columns of the data are aggregated, which gives a
smaller problem of the form~\eqref{eq:lcot} whose solution is expanded
exactly to a solution of~\eqref{eq:lcot}. We call \ours{}-2D the version
of \ours{} that uses the Kronecker structure of Section~\ref{sec:early} on class
A. For the grid problems with the Manhattan cost and one dense side
constraint and $m=n\geq16384$, the full phase is replaced by a problem on coarser grids,
obtained by merging $2\times2$ blocks of grid points, whose lifted
solution provides the starting point and part of the free set. Algorithm~\ref{alg:main} uses $\rho_0=0.3$, $\theta_1=0.5$ and $\theta_2=0.7$, and the fixing rule~\eqref{eq:screen} uses $\delta=10^{-2}$ and
$\zeta=10^{-3}$, except $\zeta=10^{-5}$ for problems with row-wise
inequality constraints, and all other parameters of
Algorithm~\ref{alg:main} are the same for all problems. To accelerate the reduced phase, the shrinking of Section~\ref{sec:complete} is applied with each pricing once $\rho_k\leq10^{-3}$, which keeps the reduced problems small. The
remaining parameter values and further implementation details are given
in the code repository.

\medskip
\par\noindent\tb{Residuals and stopping.}
We evaluate every returned solution by the relative KKT residual
$\eta_{\max}$ in~\eqref{eq:residuals} on the original unscaled problem, computed from the returned $(P,y)$. For each tier, a solution
is accurate if $\eta_{\max}\leq{\rm tol}$. The time of an inaccurate
solution, returned with $\eta_{\max}>{\rm tol}$ after the retry, is
underlined, as is the time limit.

\medskip
\par\noindent\tb{Platforms and precision.}
CPU experiments are run on a workstation with an Intel Xeon W-3335
processor at $3.40$ GHz and $128$ GiB of memory, using one computational
thread. GPU experiments are run on the same workstation with one NVIDIA
GeForce RTX 3090 GPU with $24$ GiB of memory and one CPU thread. \ours{} is
implemented in Python with C++ kernels on the CPU and with CuPy on the GPU. The GPU version runs all steps on the GPU,
except the sparse LU factorizations of $M$, which are
computed on the CPU. All computations, including every residual
evaluation, use double precision, except the dense Cholesky factorization of
$M$ and the evaluation of $X_k(y)$ in the full phase on the GPU for problems with bounds in tier M, which use single precision.

\subsection{Test problems}\label{sec:num-problems}
We group the test problems into four classes. Class A consists of OT
problems without bound or side constraints. Class B has bound
constraints and no side constraints, class C has side constraints and no
bound constraints, and class D has both. The problems A1, A2, B1, B2 and C1--C4 are taken from the literature, and D1--D3
combine the bounds of class B with side constraints of class C. Table~\ref{tab:families} summarizes the constraints of each problem.

\begin{table}[!htbp]
\centering
\caption{Test problems, $m=n\in\{4096,16384\}$.}\label{tab:families}
\begin{footnotesize}
\setlength{\tabcolsep}{2.7pt}
\begin{tabular}{llccccl}
\toprule
& & & \multicolumn{3}{c}{Side constraints} & \\
\cmidrule(lr){4-6}
Prob. & Description & Bounds & Type & Eq. & Ineq. & Ref. \\
\midrule
A1 & OT, WhiteNoise & \textendash & \textendash & \textendash & \textendash & \cite{schrieber2016dotmark} \\
A2 & OT, ClassicImages & \textendash & \textendash & \textendash & \textendash & \cite{schrieber2016dotmark} \\
\addlinespace[2pt]
B1 & capacity-constrained OT & $n^2$ & \textendash & \textendash & \textendash & \cite[Sec.~4.1]{chu2023ieppa} \\
B2 & capacity-constrained OT, grid & $n^2$ & \textendash & \textendash & \textendash & \cite[Sec.~3.5]{wu2023double} \\
\addlinespace[2pt]
C1 & Pareto transport & \textendash & dense & \textendash & $1$ & \cite[Sec.~5]{tang2024constrained} \\
C2 & random assignment & \textendash & dense & $1$ & $1$ & \cite[Sec.~5]{tang2024constrained} \\
C3 & balanced allocation & \textendash & row-wise & $n$ & \textendash & \cite[Secs.~3, 6]{tang2025martingale} \\
C4 & stochastic ranking & \textendash & row-wise & \textendash & $\lceil n/20\rceil-1$ & \cite[Sec.~6]{tang2025martingale} \\
\addlinespace[2pt]
D1 & C1-, C2-type with capacities & $n^2$ & dense & $1$ & $4$ & \cite{chu2023ieppa,tang2024constrained} \\
D2 & C3 with capacities & $n^2$ & row-wise & $n$ & \textendash & \cite[Secs.~3, 6]{tang2025martingale} \\
D3 & C4-type with capacities & $n^2$ & row-wise & \textendash & $\lceil n/20\rceil$ & \cite[Sec.~6]{tang2025martingale} \\
\bottomrule
\end{tabular}
\end{footnotesize}
\end{table}

The generation of the data of each problem is given in Appendix~\ref{sec:app-problems}.

\subsection{Compared methods and settings}\label{sec:num-setup}
\par\noindent\tb{Compared methods.}
The methods in Table~\ref{tab:methods}, except those in its last
group, receive the LP~\eqref{eq:lcot} in a standard sparse
or dense format, or the data $(a,b,C)$ for class A, and do not use the
grid structure of A1, A2, B2 and C1. Among the methods with public code or an available solver, we keep those that return accurate solutions on a screening set of smaller problems and are not slower than another kept method of the same type on every screening problem; the screening results are given in the code repository. In addition, iEPPA is kept for class B, for which it is designed, and Gurobi-PDHG on the CPU to report a first-order method. 
Table~\ref{tab:methods} lists the kept methods, the platforms of their codes and the classes to which they apply. On each class, we run the methods kept by the screening of that class.

We also compare the methods that use the
grid structure of class A. The Kronecker structure of
Section~\ref{sec:early} is used for C1 and for \ours{}-2D on A1 and A2. \ours{}-2D is
compared with BADMM-2D~\cite{hou2026otbadmm},
HOT~\cite{zhang2025hot}, HALO~\cite{xia2026halo} and
HELLO~\cite{xia2026hello}, which use the grid coordinates and the
squared Euclidean cost. Their codes and settings follow~\cite{hou2026otbadmm},
their tolerances follow the tiers where a method has one, and all other
parameters retain their defaults.

\begin{table}[!htbp]
\centering
\caption{Compared methods. LEMON-CS is the cost scaling method of LEMON, iEPPA is an inexact entropic proximal point method and SqSN is a sparse smoothing Newton method.}\label{tab:methods}
\footnotesize
\setlength{\tabcolsep}{2.4pt}
\begin{tabular}{@{}lcccl@{}}
\toprule
Method & CPU & GPU & Classes & Software\\
\midrule
\multicolumn{5}{@{}l}{\emph{Simplex methods}}\\
Gurobi-DS & $\checkmark$ & \textendash & A--D & Gurobi 13.0.3~\cite{gurobimanual}\\
CPLEX-DS & $\checkmark$ & \textendash & A--D & CPLEX 22.2~\cite{ibmcplexmanual}\\
CPLEX-Net & $\checkmark$ & \textendash & A, B & CPLEX 22.2~\cite{ibmcplexmanual}\\
LEMON-Net & $\checkmark$ & \textendash & A, B & LEMON 1.3.1~\cite{dezso2011lemon}\\
POT-EMD & $\checkmark$ & \textendash & A & POT 0.9.5~\cite{POT}\\
\addlinespace[2pt]\multicolumn{5}{@{}l}{\emph{Interior-point methods}}\\
Gurobi-Bar & $\checkmark$ & \textendash & A--D & Gurobi 13.0.3~\cite{gurobimanual}\\
CPLEX-Bar & $\checkmark$ & \textendash & A--D & CPLEX 22.2~\cite{ibmcplexmanual}\\
MOSEK-IPM & $\checkmark$ & \textendash & A--D & MOSEK 11~\cite{mosekmanual}\\
\addlinespace[2pt]\multicolumn{5}{@{}l}{\emph{Other methods}}\\
LEMON-CS & $\checkmark$ & \textendash & A, B & LEMON 1.3.1~\cite{dezso2011lemon}\\
iEPPA & $\checkmark$ & \textendash & B & code of~\cite{chu2023ieppa}\\
SqSN & $\checkmark$ & \textendash & A & code of~\cite{hou2024sparse}\\
\addlinespace[2pt]\multicolumn{5}{@{}l}{\emph{First-order methods}}\\
HPR-LP & \textendash & $\checkmark$ & A--D & HPR-LP-C 0.1.3~\cite{chen2025hprlp}\\
cuPDLPx & \textendash & $\checkmark$ & A--D & cuPDLPx 0.3.0~\cite{lu2025cupdlpx}\\
cuOpt-PDLP & \textendash & $\checkmark$ & A--D & cuOpt 26.10~\cite{cuoptsoftware}\\
Gurobi-PDHG & $\checkmark$ & $\checkmark$ & A--D & Gurobi 13.0.3~\cite{gurobimanual}\\
PDOT & \textendash & $\checkmark$ & A & code of~\cite{lu2024pdot}\\
BADMM & $\checkmark$ & $\checkmark$ & A & code of~\cite{hou2026otbadmm}\\
\addlinespace[2pt]\multicolumn{5}{@{}l}{\emph{Methods using the grid structure}}\\
BADMM-2D & $\checkmark$ & $\checkmark$ & A & code of~\cite{hou2026otbadmm}\\
HOT & $\checkmark$ & $\checkmark$ & A & code of~\cite{zhang2025hot}\\
HALO & \textendash & $\checkmark$ & A & code of~\cite{xia2026halo}\\
HELLO & \textendash & $\checkmark$ & A & code of~\cite{xia2026hello}\\
\bottomrule
\end{tabular}
\end{table}

\medskip
\par\noindent\tb{Settings.}
The stopping tolerance of every compared method except the simplex
methods is $10^{-5}$ in tier M
and $10^{-8}$ in tier H. The tolerances of the simplex methods are
the feasibility and optimality tolerances of their pivots rather than
stopping tolerances. We therefore run the simplex methods with the
tolerance $10^{-8}$ and report the same run in both tiers. In tier M, the crossover of the interior-point
and PDHG methods is switched off. All other parameters retain their defaults, except the penalty parameter of BADMM and BADMM-2D in tier H (Appendix~\ref{sec:app-problems}). A method that terminates normally with $\eta_{\max}>10{\rm tol}$
for the residuals~\eqref{eq:residuals} is retried once with tolerance ${\rm tol}/10$, and the time of the retry is reported. A result with ${\rm tol}<\eta_{\max}\leq10{\rm tol}$ is reported as
inaccurate.
Every method, including \ours{}, is run on the platforms of
Section~\ref{sec:num-impl} with a time limit of $3600$ seconds. Each run may use at most $64$ GiB of the $128$ GiB of host memory, and each GPU run
also at most the $24$ GiB of GPU memory.

\medskip
\par\noindent\tb{Table notation.}
Time is reported in seconds and memory in GiB, the GPU memory for the
GPU. Tables~\ref{tab:cpu} and~\ref{tab:gpu} report \ours{} and the
fastest accurate method of each group. If no method of a group is
accurate, they report the member with the smallest $\eta_{\max}$, with its
underlined time and the $\eta_{\max}$ and memory of its returned point. 
An underlined $3600.0$ denotes the time
limit, and a dash for $\eta_{\max}$ means that no iterate is returned.
Otherwise, they report ``E" for a termination without a solution, ``ML" for the memory
limit, including runs not started because their predicted memory
exceeds it, or n.r.\ for a method that is not run because it reached a
limit on the smaller instance of the same problem. The column ``Faster" gives the time of the fastest accurate compared method divided by the time of \ours{}. 
If no compared method is accurate and at least one reaches the time limit, the column gives the lower bound $3600$ seconds divided by the time of \ours{}, marked by~$>$. Otherwise, the column shows a dash. For classes A and B,
the simplex entries include the network simplex methods. For class A,
BADMM is compared separately in Section~\ref{sec:num-badmm}. 
The results of LEMON-CS, iEPPA and SqSN are reported only in
the code repository, which gives the results of all methods.

\subsection{Overall results}\label{sec:num-cpu}\label{sec:num-gpu}\label{sec:num-overall}
\begin{figure}[!htbp]
\centering
\includegraphics[width=0.9\textwidth]{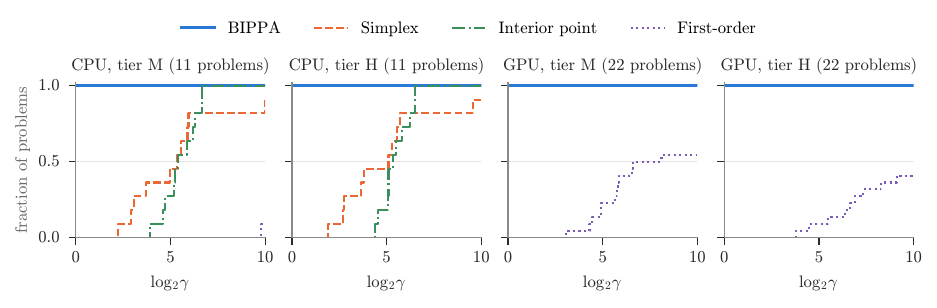}
\caption{Performance profiles of \ours{} and the compared method groups.}\label{fig:profile}
\end{figure}

Tables~\ref{tab:cpu} and~\ref{tab:gpu} compare \ours{} with the fastest compared method of each group on all problems.
Figure~\ref{fig:profile} summarizes them by performance
profiles~\cite{dolan2002benchmarking}. For $\gamma\geq1$, the curve of a
method gives the fraction of the problems that it solves accurately
within a factor $\gamma$ of the time of the fastest method on that problem.
The curve of \ours{} equals one at $\gamma=1$ in all four panels, so \ours{}
is the fastest accurate method on every problem among the methods of
Tables~\ref{tab:cpu} and~\ref{tab:gpu}.

\providecommand{\otnum}[3]{\mbox{#1e\makebox[0.65em][c]{\ensuremath{#2}}#3}}
\begin{table}[!htbp]
\centering
\caption{CPU results, $m=n=4096$: \ours{} and the fastest method of each group.}\label{tab:cpu}
\scriptsize
\setlength{\tabcolsep}{2.4pt}
\resizebox{\textwidth}{!}{%
\begin{tabular}{@{}lrrrlrrrlrrrrrrr@{}}
\toprule
 & \multicolumn{3}{c}{Ours} & \multicolumn{4}{c}{Simplex} & \multicolumn{4}{c}{Interior point} & \multicolumn{3}{c}{First-order (Gurobi-PDHG)} &  \\
\cmidrule(lr){2-4}\cmidrule(lr){5-8}\cmidrule(lr){9-12}\cmidrule(lr){13-15}
Prob. & Time & $\eta_{\max}$ & Mem & Method & Time & $\eta_{\max}$ & Mem & Method & Time & $\eta_{\max}$ & Mem & Time & $\eta_{\max}$ & Mem & Faster \\
\midrule
\multicolumn{16}{l}{Tier M (${\rm tol}=10^{-5}$)} \\
A1 & {1.8} & \otnum{2.1}{-}{06} & 0.8 & POT-EMD & 8.2 & \otnum{1.5}{-}{13} & 1.0 & Gurobi-Bar & 175.4 & \otnum{4.0}{-}{06} & 14.3 & \underline{3600.0} & \otnum{2.3}{-}{05} & 14.3 & \textbf{5} \\
A2 & {1.8} & \otnum{2.2}{-}{06} & 0.8 & LEMON-Net & 14.6 & \otnum{7.1}{-}{14} & 2.5 & Gurobi-Bar & 176.0 & \otnum{4.6}{-}{06} & 14.3 & \underline{3600.0} & \otnum{1.4}{-}{04} & 14.3 & \textbf{8} \\
B1 & 4.9 & \otnum{3.1}{-}{06} & 0.9 & CPLEX-DS & 223.1 & \otnum{2.5}{-}{15} & 5.2 & Gurobi-Bar & 205.1 & \otnum{7.7}{-}{07} & 14.4 & \underline{1035.3} & \otnum{1.9}{-}{05} & 14.4 & \textbf{42} \\
B2 & 3.4 & \otnum{5.3}{-}{06} & 0.8 & CPLEX-Net & 138.0 & \otnum{3.4}{-}{17} & 4.9 & Gurobi-Bar & 190.0 & \otnum{5.0}{-}{07} & 14.4 & 2983.9 & \otnum{4.0}{-}{06} & 14.4 & \textbf{41} \\
C1 & 16.6 & \otnum{5.8}{-}{06} & 1.0 & CPLEX-DS & 121.4 & \otnum{1.6}{-}{16} & 8.0 & MOSEK-IPM & 240.1 & \otnum{1.6}{-}{08} & 15.3 & \underline{3600.0} & \otnum{6.5}{-}{04} & 15.7 & \textbf{7} \\
C2 & 5.1 & \otnum{8.8}{-}{06} & 1.1 & CPLEX-DS & 65.7 & \otnum{6.5}{-}{16} & 9.1 & Gurobi-Bar & 180.2 & \otnum{5.6}{-}{06} & 17.6 & \underline{3600.0} & \otnum{5.8}{-}{05} & 17.6 & \textbf{13} \\
C3 & 2.2 & \otnum{3.8}{-}{06} & 0.8 & Gurobi-DS & 66.7 & \otnum{2.4}{-}{17} & 11.7 & Gurobi-Bar & 154.8 & \otnum{4.6}{-}{06} & 14.9 & \underline{3600.0} & \otnum{3.4}{-}{05} & 14.9 & \textbf{31} \\
C4 & 7.7 & \otnum{7.1}{-}{06} & 1.0 & Gurobi-DS & \underline{3600.0} & \textendash & 15.7 & MOSEK-IPM & 181.1 & \otnum{5.2}{-}{07} & 15.4 & \underline{3600.0} & \otnum{6.4}{-}{05} & 15.7 & \textbf{23} \\
D1 & 20.8 & \otnum{2.1}{-}{06} & 2.7 & Gurobi-DS & 1219.8 & \otnum{4.3}{-}{14} & 22.1 & MOSEK-IPM & 784.5 & \otnum{3.4}{-}{09} & 22.9 & \underline{3600.0} & \otnum{8.3}{-}{05} & 22.1 & \textbf{38} \\
D2 & 2.8 & \otnum{4.5}{-}{06} & 0.9 & Gurobi-DS & 2785.1 & \otnum{1.9}{-}{19} & 11.9 & Gurobi-Bar & 215.2 & \otnum{1.2}{-}{07} & 14.9 & \underline{3600.0} & \otnum{7.3}{-}{05} & 14.9 & \textbf{77} \\
D3 & 9.6 & \otnum{3.2}{-}{06} & 1.2 & Gurobi-DS & 586.1 & \otnum{1.3}{-}{17} & 15.8 & CPLEX-Bar & 247.2 & \otnum{5.7}{-}{07} & 9.7 & \underline{3600.0} & \otnum{2.4}{-}{04} & 16.3 & \textbf{26} \\
\midrule
\multicolumn{16}{l}{Tier H (${\rm tol}=10^{-8}$)} \\
A1 & {2.2} & \otnum{5.6}{-}{09} & 0.8 & POT-EMD & 8.2 & \otnum{1.5}{-}{13} & 1.0 & Gurobi-Bar & 196.0 & \otnum{1.1}{-}{18} & 14.2 & \underline{3600.0} & \textendash & 11.5 & \textbf{4} \\
A2 & {2.3} & \otnum{3.0}{-}{09} & 0.8 & LEMON-Net & 14.6 & \otnum{7.1}{-}{14} & 2.5 & Gurobi-Bar & 197.5 & \otnum{1.6}{-}{16} & 14.2 & \underline{3600.0} & \textendash & 12.1 & \textbf{6} \\
B1 & 5.8 & \otnum{8.7}{-}{09} & 0.9 & CPLEX-DS & 223.1 & \otnum{2.5}{-}{15} & 5.2 & MOSEK-IPM & 260.3 & \otnum{2.5}{-}{15} & 17.8 & \underline{3600.0} & \textendash & 11.6 & \textbf{38} \\
B2 & 4.1 & \otnum{6.1}{-}{09} & 0.8 & CPLEX-Net & 138.0 & \otnum{3.4}{-}{17} & 4.9 & MOSEK-IPM & 225.7 & \otnum{2.7}{-}{12} & 17.9 & \underline{3600.0} & \textendash & 11.6 & \textbf{33} \\
C1 & 18.3 & \otnum{2.0}{-}{11} & 1.0 & CPLEX-DS & 121.4 & \otnum{1.6}{-}{16} & 8.0 & Gurobi-Bar & 378.4 & \otnum{1.6}{-}{16} & 15.6 & \underline{3600.0} & \textendash & 13.0 & \textbf{7} \\
C2 & 5.4 & \otnum{8.0}{-}{09} & 1.1 & CPLEX-DS & 65.7 & \otnum{6.5}{-}{16} & 9.1 & MOSEK-IPM & 181.1 & \otnum{9.6}{-}{10} & 19.0 & \underline{3600.0} & \textendash & 14.5 & \textbf{12} \\
C3 & 4.9 & \otnum{9.3}{-}{09} & 0.8 & Gurobi-DS & 66.7 & \otnum{2.4}{-}{17} & 11.7 & MOSEK-IPM & 198.8 & \otnum{9.3}{-}{10} & 14.4 & \underline{3600.0} & \textendash & 11.8 & \textbf{14} \\
C4 & 22.6 & \otnum{9.8}{-}{09} & 1.2 & Gurobi-DS & \underline{3600.0} & \textendash & 15.7 & CPLEX-Bar & 514.6 & \otnum{1.5}{-}{09} & 8.2 & \underline{3600.0} & \textendash & 13.4 & \textbf{23} \\
D1 & 23.9 & \otnum{4.3}{-}{09} & 2.7 & Gurobi-DS & 1219.8 & \otnum{4.3}{-}{14} & 22.1 & MOSEK-IPM & 791.1 & \otnum{4.1}{-}{14} & 25.1 & \underline{3600.0} & \textendash & 21.8 & \textbf{33} \\
D2 & 3.8 & \otnum{3.1}{-}{09} & 0.9 & Gurobi-DS & 2785.1 & \otnum{1.9}{-}{19} & 11.9 & MOSEK-IPM & 285.4 & \otnum{2.5}{-}{13} & 16.2 & \underline{3600.0} & \textendash & 11.8 & \textbf{76} \\
D3 & 12.6 & \otnum{4.1}{-}{09} & 1.2 & Gurobi-DS & 586.1 & \otnum{1.3}{-}{17} & 15.8 & Gurobi-Bar & 428.5 & \otnum{1.0}{-}{15} & 15.8 & \underline{3600.0} & \textendash & 13.5 & \textbf{34} \\
\bottomrule
\end{tabular}}
\end{table}

\medskip
\par\noindent\tb{CPU.}
As shown in Table~\ref{tab:cpu}, \ours{} solves all problems to the
required accuracy in both tiers and is faster than the fastest
compared method of each group on every problem. On classes B--D, it is more than $6$ times faster than
the fastest compared method on every problem in both tiers, and the
speedup reaches $77$ on D2 in tier M.
Moreover, \ours{} uses less than $3$ GiB of memory on all problems with $n=4096$,
whereas the compared methods use up to about $25$ GiB. On class A, which has
neither bounds nor side constraints, \ours{} is still about $4$ to $8$ times
faster than the highly efficient network simplex methods. The comparison with
BADMM~\cite{hou2026otbadmm} is given in Section~\ref{sec:num-badmm}.

\providecommand{\otnum}[3]{\mbox{#1e\makebox[0.65em][c]{\ensuremath{#2}}#3}}
\begin{table}[!htbp]
\centering
\caption{GPU results: \ours{} and the fastest first-order method.}\label{tab:gpu}
\scriptsize
\setlength{\tabcolsep}{2.2pt}
\resizebox{\textwidth}{!}{%
\begin{tabular}{@{}lrrrlrrrrrrrlrrrr@{}}
\toprule
 & \multicolumn{8}{c}{$m=n=4096$} & \multicolumn{8}{c}{$m=n=16384$} \\
\cmidrule(lr){2-9}\cmidrule(lr){10-17}
 & \multicolumn{3}{c}{Ours} & \multicolumn{4}{c}{First-order} &  & \multicolumn{3}{c}{Ours} & \multicolumn{4}{c}{First-order} &  \\
\cmidrule(lr){2-4}\cmidrule(lr){5-8}\cmidrule(lr){10-12}\cmidrule(lr){13-16}
Prob. & Time & $\eta_{\max}$ & Mem & Method & Time & $\eta_{\max}$ & Mem & Faster & Time & $\eta_{\max}$ & Mem & Method & Time & $\eta_{\max}$ & Mem & Faster \\
\midrule
\multicolumn{17}{l}{Tier M (${\rm tol}=10^{-5}$)} \\
A1 & {0.5} & \otnum{2.1}{-}{06} & 1.1 & PDOT & 28.0 & \otnum{6.4}{-}{06} & 12.8 & \textbf{56} & {1.0} & \otnum{4.7}{-}{06} & 8.6 & PDOT & 268.6 & \otnum{8.8}{-}{06} & 24.0 & \textbf{268} \\
A2 & {0.6} & \otnum{2.2}{-}{06} & 1.1 & HPR-LP & 11.8 & \otnum{1.0}{-}{05} & 6.3 & \textbf{19} & {1.1} & \otnum{5.1}{-}{06} & 8.6 & PDOT & \underline{3600.0} & \otnum{1.5}{-}{04} & 24.0 & \textbf{$>$3246} \\
B1 & 0.3 & \otnum{3.1}{-}{06} & 1.1 & HPR-LP & 17.1 & \otnum{3.1}{-}{07} & 5.8 & \textbf{53} & 1.2 & \otnum{8.0}{-}{06} & 6.6 & \textendash & ML & \textendash & \textendash & \textendash \\
B2 & 0.3 & \otnum{5.3}{-}{06} & 1.0 & HPR-LP & 15.9 & \otnum{1.8}{-}{08} & 5.8 & \textbf{49} & 1.6 & \otnum{2.1}{-}{06} & 6.9 & \textendash & ML & \textendash & \textendash & \textendash \\
C1 & 9.3 & \otnum{5.4}{-}{06} & 2.4 & cuOpt-PDLP & 75.3 & \otnum{7.7}{-}{06} & 6.5 & \textbf{8} & 65.4 & \otnum{5.5}{-}{06} & 8.5 & \textendash & ML & \textendash & \textendash & \textendash \\
C2 & 0.7 & \otnum{8.8}{-}{06} & 1.6 & cuOpt-PDLP & 62.8 & \otnum{9.1}{-}{06} & 7.3 & \textbf{96} & 3.9 & \otnum{5.6}{-}{06} & 16.6 & \textendash & ML & \textendash & \textendash & \textendash \\
C3 & 0.5 & \otnum{3.8}{-}{06} & 1.1 & HPR-LP & 10.7 & \otnum{8.4}{-}{06} & 7.0 & \textbf{21} & 1.9 & \otnum{5.0}{-}{06} & 8.6 & \textendash & ML & \textendash & \textendash & \textendash \\
C4 & 0.7 & \otnum{7.1}{-}{06} & 1.2 & cuPDLPx & 19.5 & \otnum{9.6}{-}{06} & 3.6 & \textbf{29} & 5.8 & \otnum{5.7}{-}{06} & 9.4 & \textendash & ML & \textendash & \textendash & \textendash \\
D1 & 1.1 & \otnum{2.1}{-}{06} & 1.7 & cuOpt-PDLP & 101.4 & \otnum{1.8}{-}{07} & 10.3 & \textbf{93} & 9.3 & \otnum{5.9}{-}{06} & 18.6 & \textendash & ML & \textendash & \textendash & \textendash \\
D2 & 0.4 & \otnum{4.5}{-}{06} & 1.0 & HPR-LP & 23.2 & \otnum{6.4}{-}{08} & 5.9 & \textbf{56} & 1.5 & \otnum{6.7}{-}{06} & 7.0 & \textendash & ML & \textendash & \textendash & \textendash \\
D3 & 0.5 & \otnum{3.2}{-}{06} & 1.5 & HPR-LP & 15.8 & \otnum{6.3}{-}{07} & 7.2 & \textbf{29} & 4.8 & \otnum{1.0}{-}{06} & 13.6 & \textendash & ML & \textendash & \textendash & \textendash \\
\midrule
\multicolumn{17}{l}{Tier H (${\rm tol}=10^{-8}$)} \\
A1 & {1.0} & \otnum{5.6}{-}{09} & 1.1 & Gurobi-PDHG & 312.4 & \otnum{1.5}{-}{18} & 3.1 & \textbf{309} & {3.5} & \otnum{3.4}{-}{09} & 8.6 & PDOT & \underline{3600.0} & \otnum{6.1}{-}{07} & 24.0 & \textbf{$>$1016} \\
A2 & {1.1} & \otnum{3.1}{-}{09} & 1.0 & HPR-LP & 24.1 & \otnum{9.5}{-}{09} & 6.6 & \textbf{23} & {3.9} & \otnum{5.5}{-}{09} & 8.6 & PDOT & \underline{3600.0} & \otnum{9.2}{-}{05} & 24.0 & \textbf{$>$917} \\
B1 & 0.4 & \otnum{8.7}{-}{09} & 1.1 & HPR-LP & 41.0 & \otnum{4.3}{-}{10} & 5.9 & \textbf{100} & 1.4 & \otnum{9.9}{-}{09} & 6.6 & \textendash & ML & \textendash & \textendash & \textendash \\
B2 & 0.6 & \otnum{6.1}{-}{09} & 1.0 & HPR-LP & 28.6 & \otnum{2.4}{-}{10} & 5.9 & \textbf{44} & 2.1 & \otnum{4.6}{-}{09} & 6.6 & \textendash & ML & \textendash & \textendash & \textendash \\
C1 & 10.6 & \otnum{1.1}{-}{11} & 2.4 & cuOpt-PDLP & \underline{3600.0} & \otnum{6.6}{-}{07} & 6.5 & \textbf{$>$340} & 103.2 & \otnum{9.4}{-}{09} & 8.5 & \textendash & n.r. & \textendash & \textendash & \textendash \\
C2 & 1.3 & \otnum{8.0}{-}{09} & 1.6 & HPR-LP & 150.0 & \otnum{7.2}{-}{09} & 13.3 & \textbf{117} & 4.5 & \otnum{5.6}{-}{09} & 16.6 & \textendash & ML & \textendash & \textendash & \textendash \\
C3 & 4.9 & \otnum{7.6}{-}{09} & 1.0 & HPR-LP & 67.9 & \otnum{9.5}{-}{09} & 7.0 & \textbf{14} & 5.8 & \otnum{9.6}{-}{09} & 8.6 & \textendash & ML & \textendash & \textendash & \textendash \\
C4 & 1.8 & \otnum{9.8}{-}{09} & 2.7 & cuOpt-PDLP & 285.9 & \otnum{5.4}{-}{09} & 5.5 & \textbf{159} & 18.7 & \otnum{6.4}{-}{09} & 12.4 & \textendash & ML & \textendash & \textendash & \textendash \\
D1 & 1.3 & \otnum{4.3}{-}{09} & 1.7 & HPR-LP & \underline{220.0} & \otnum{1.2}{-}{08} & 10.0 & \textendash & 10.3 & \otnum{9.4}{-}{09} & 18.6 & \textendash & ML & \textendash & \textendash & \textendash \\
D2 & 0.6 & \otnum{3.1}{-}{09} & 1.0 & HPR-LP & 300.1 & \otnum{3.1}{-}{13} & 5.9 & \textbf{539} & 1.8 & \otnum{4.8}{-}{09} & 6.8 & \textendash & ML & \textendash & \textendash & \textendash \\
D3 & 0.7 & \otnum{4.1}{-}{09} & 1.5 & HPR-LP & 57.5 & \otnum{5.9}{-}{09} & 6.9 & \textbf{82} & 6.5 & \otnum{4.7}{-}{09} & 13.9 & \textendash & ML & \textendash & \textendash & \textendash \\
\bottomrule
\end{tabular}}
\end{table}

\par\noindent\tb{GPU.}
Table~\ref{tab:gpu} compares \ours{} with GPU-based first-order methods.
The advantage of \ours{} becomes more pronounced on the GPU platform. With
$n=4096$, \ours{} solves every problem within $11$ seconds, and it can be
more than $500$ times faster than the fastest accurate GPU method in tier
H. With $n=16384$, the problems have about $2.7\times10^{8}$ variables.
No compared GPU method returns an accurate solution for a problem of classes B--D within the time and memory limits, whereas
\ours{} solves all of them in both tiers within about two minutes. While
the number of variables grows by a factor of $16$, the time of \ours{}
grows by a factor of at most $11$, and the numbers of steps stay close or decrease except on C1 (Section~\ref{sec:num-behaviour}). Moreover, with $n=4096$, the GPU
version of \ours{} is up to $19$ times faster than its CPU version.

\subsection{Comparison with BADMM on class A}\label{sec:num-badmm}
\providecommand{\otnum}[3]{\mbox{#1e\makebox[0.65em][c]{\ensuremath{#2}}#3}}
\begin{table}[!htbp]
\centering
\caption{Times (s) of \ours{} and BADMM on class A.}\label{tab:ot-badmm}
\begin{footnotesize}
\setlength{\tabcolsep}{2.4pt}
\begin{tabular}{@{}lrrrrr@{}}
\toprule
\multicolumn{6}{l}{CPU} \\
& & \multicolumn{2}{c}{General cost} & \multicolumn{2}{c}{Grid} \\
\cmidrule(lr){3-4}\cmidrule(lr){5-6}
Problem & $n$ & \ours{} & BADMM & \ours{}-2D & BADMM-2D \\
\multicolumn{6}{l}{Tier M (${\rm tol}=10^{-5}$)} \\
A1 & 4096 & 1.8 & 17.3 & 1.1 & 0.6 \\
 & 16384 & 33.9 & 279.1 & 15.6 & 4.9 \\
A2 & 4096 & 1.8 & 27.5 & 1.3 & 0.9 \\
 & 16384 & 33.0 & 298.8 & 15.5 & 5.4 \\
\midrule
\multicolumn{6}{l}{Tier H (${\rm tol}=10^{-8}$)} \\
A1 & 4096 & 2.2 & 2553.3 & 1.7 & 125.8 \\
 & 16384 & 39.8 & \underline{3600.0} & 23.1 & \underline{3600.0} \\
A2 & 4096 & 2.3 & \underline{3600.0} & 1.7 & 211.4 \\
 & 16384 & 43.3 & \underline{3600.0} & 23.4 & \underline{3600.0} \\
\bottomrule
\end{tabular}

\par\smallskip

\begin{tabular}{@{}lrrrrr@{}}
\toprule
\multicolumn{6}{l}{GPU} \\
& & \multicolumn{2}{c}{General cost} & \multicolumn{2}{c}{Grid} \\
\cmidrule(lr){3-4}\cmidrule(lr){5-6}
Problem & $n$ & \ours{} & BADMM & \ours{}-2D & BADMM-2D \\
\multicolumn{6}{l}{Tier M (${\rm tol}=10^{-5}$)} \\
A1 & 4096 & 0.5 & 0.5 & 0.6 & 0.4 \\
 & 16384 & 1.0 & 3.1 & 0.8 & 0.4 \\
A2 & 4096 & 0.6 & 0.5 & 0.5 & 0.6 \\
 & 16384 & 1.1 & 3.1 & 0.8 & 0.5 \\
\midrule
\multicolumn{6}{l}{Tier H (${\rm tol}=10^{-8}$)} \\
A1 & 4096 & 1.0 & 78.2 & 1.0 & 84.9 \\
 & 16384 & 3.5 & 2485.0 & 2.8 & 680.7 \\
A2 & 4096 & 1.1 & 172.6 & 1.1 & 155.6 \\
 & 16384 & 3.9 & \underline{3600.0} & 2.9 & 1190.7 \\
\bottomrule
\end{tabular}
\end{footnotesize}
\end{table}

Table~\ref{tab:ot-badmm} compares \ours{} with the BADMM
of~\cite{hou2026otbadmm} for general costs and \ours{}-2D with BADMM-2D
on the grids. BADMM and BADMM-2D are first-order methods designed for moderate accuracy and are competitive in tier M, where BADMM-2D is faster than \ours{}-2D in most cases. The main advantage of \ours{} is that high accuracy comes
at little extra cost. From tier M to tier H, the time of \ours{} and
\ours{}-2D grows by a factor of at most $4$, since $\eta_{\max}$
decreases by a nearly constant factor per step of the reduced phase. In contrast,
BADMM and BADMM-2D reach the tolerance of tier H in $10$ of the $16$ cases
within the time limit, and they are then $75$ to over $1100$ times
slower.
The code repository also gives 
the comparison with HOT,
HALO and HELLO, which use the grid structure as well. In tier H,
\ours{}-2D is faster than these methods in every case. 

\subsection{Behaviour of the method}\label{sec:num-behaviour}
\begin{figure}[!htbp]
\centering
\includegraphics[width=\textwidth]{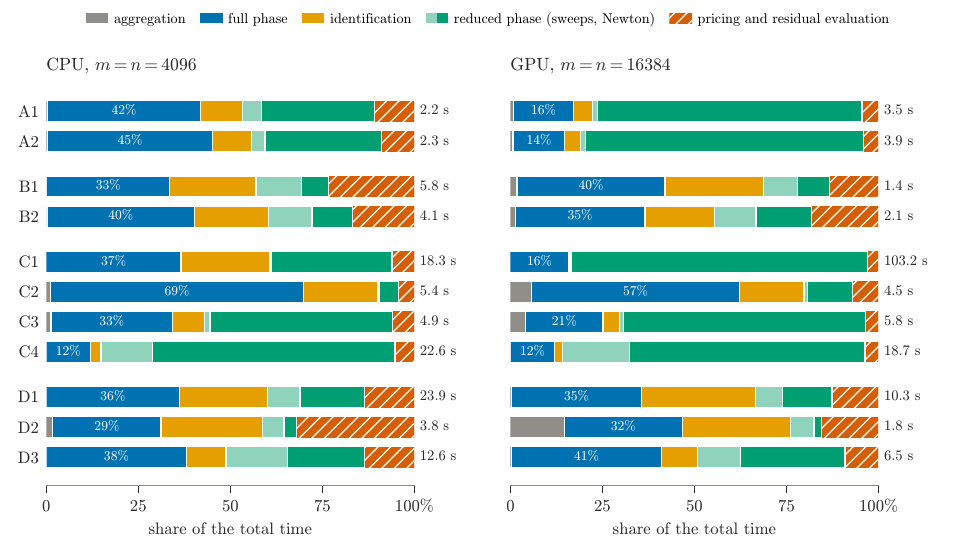}
\caption{Shares of the components in the total time of \ours{}, tier
H. On C1 with $m=n=16384$, the full phase is the coarse-grid start.}\label{fig:phases}
\end{figure}

Table~\ref{tab:behaviour} reports the work of \ours{} in tier H
on the GPU with $m=n=16384$, where CG counts the 
total number of conjugate gradient
iterations and repairs are those of
Section~\ref{sec:complete}. On C1, the coarse-grid start of
Section~\ref{sec:grids} replaces the full phase. The table shows that the
identification reduces the problems substantially. After the
identification, the free set contains at most $25\%$ of the entries on
all problems, and at the end it contains at most about $1\%$ of
the entries on all problems except C4 and D3. \ours{} then requires
only $7$ to $16$ steps in the reduced phase, except $45$ on C1, and most problems require no repair.
Figure~\ref{fig:phases} shows that the pricing and the
residual evaluation of Proposition~\ref{prop:certificate} take at most about one third of the total time on the CPU and less than $20\%$ on the GPU.

\begin{table}[!htbp]
\centering
\begin{threeparttable}
\caption{Statistics of \ours{}, tier H, GPU, $m=n=16384$.}\label{tab:behaviour}
\begin{footnotesize}
\setlength{\tabcolsep}{4pt}
\begin{tabular}{lrrrrrrr}
\toprule
& \multicolumn{2}{c}{$|\cR|/mn$ (\%)} & \multicolumn{2}{c}{Steps} & Newton & CG & \\
\cmidrule(lr){2-3}\cmidrule(lr){4-5}
Problem & ident. & end & full & reduced & its. & its. & Repairs \\
\midrule
A1 & 1.65 & 0.59 & 6 & 14 & 44 & 841 & 0 \\
A2 & 1.58 & 0.57 & 6 & 15 & 53 & 952 & 0 \\
B1 & 11.0 & 0.98 & 2 & 7 & 7 & 11 & 0 \\
B2 & 14.8 & 0.77 & 3 & 11 & 35 & 245 & 1 \\
C1 & 0.32 & 0.09 & \textendash & 45 & 1608 & 8827 & 26 \\
C2 & 0.50 & 0.11 & 6 & 16 & 37 & 882 & 0 \\
C3 & 0.30 & 0.11 & 6 & 15 & 42 & 1265 & 0 \\
C4 & 19.4 & 19.5 & 8 & 15 & 25 & 491 & 1 \\
D1 & 24.8 & 0.58 & 1 & 12 & 57 & 574 & 1 \\
D2 & 9.21 & 0.22 & 1 & 8 & 6 & 9 & 0 \\
D3 & 24.9 & 9.71 & 8 & 7 & 15 & 31 & 1 \\
\bottomrule
\end{tabular}
\end{footnotesize}
\end{threeparttable}
\end{table}

\begin{figure}[!htbp]
\centering
\includegraphics[width=0.8\textwidth]{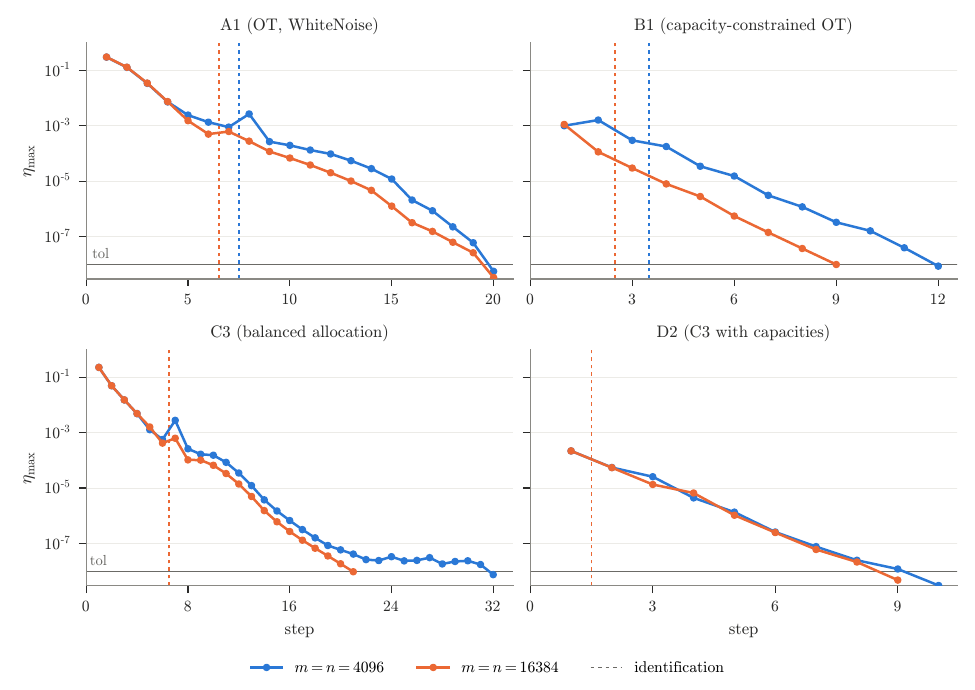}
\caption{$\eta_{\max}$ after every step of Algorithm~\ref{alg:main},
tier H, GPU.}\label{fig:steps}
\end{figure}

Figure~\ref{fig:steps} shows $\eta_{\max}$ along the full phase and
the reduced phase on one problem of each of the classes A--D. After the
switching rule~\eqref{eq:gate} stops the full phase, $\eta_{\max}$ decreases
at a nearly constant rate along the reduced phase, except for a stagnation near $3\times10^{-8}$ on C3 with $m=n=4096$. The numbers of steps for $m=n=4096$ and $m=n=16384$ are close on A1 and D2, and the larger instances need fewer steps on B1 and C3, so the growth of the time with $n$
comes from the cost per step.

\FloatBarrier
\section{Conclusions}\label{sec:conclusion}
In this paper, we have developed \ours{}, a Bregman proximal point
method with a bounded kernel for LCOT problems with bound constraints and
dense or row-wise side constraints. Its full phase identifies the entries at
their bounds, and its reduced phase solves the reduced problem by a
Newton-CG method, while pricing and the residual evaluation guarantee the required accuracy. We have established the identification of the reduced-cost signs, the $R$-linear or $R$-superlinear convergence of the relative KKT
residual and the finite termination of Algorithm~\ref{alg:main} when the reduced problems satisfy the Slater condition. \ours{} is the fastest accurate method on all test
problems with bounds or side constraints, and it solves the largest of them on one GPU, where the compared GPU methods exceed the memory or the time limit. In tier H, it also outperforms all compared methods on the plain OT problems. %

\section*{Declaration of generative AI and AI-assisted technologies}
During the preparation of this work, the authors used OpenAI Codex and
Anthropic Claude to assist with drafting and revising the manuscript, checking
mathematical arguments, and developing numerical code. The authors fully
reviewed and edited the resulting material and take full responsibility for
the content of this work.

\bibliographystyle{spmpsci}
\bibliography{references}

\clearpage

\appendix
\section{Proofs for Sections~\ref{sec:framework} and~\ref{sec:implementation}}\label{sec:proofs-method}

\begin{proof}[Proof of Proposition~\ref{prop:kernel}]
Let $\rho>0$ and $0<x'<U$, and let
$f(x)\coleq\inprod Cx+\rho D_{\phi}(x,x')$.
The feasible set $\cK$ of~\eqref{eq:standard} is nonempty by Assumption~\ref{ass:interior}, and it is compact, since it is closed and bounded. Since $f$ is continuous on $\cK$ and equals $+\infty$ outside $\{x\mid0\leq x\leq U\}$, $f$ has a minimizer over the affine set $\cF$. The minimizer $x_\rho$ is
unique, since $\phi$ is strictly convex on $\cK$. We next show that
$0<x_\rho<U$. The point $x_\rho$ minimizes $f+\delta_\cF$, where $\delta_\cF$
is the indicator function of $\cF$, so $0\in\partial(f+\delta_\cF)(x_\rho)$.
Since $\cF$ is affine and contains the point $\widehat x$ of
Assumption~\ref{ass:interior}, which lies in the interior of $\dom f$,
\cite[Theorem~23.8]{rockafellar1970convex} gives
$\partial(f+\delta_\cF)=\partial f+\partial\delta_\cF$ at $x_\rho$.
Hence $\partial f(x_\rho)\neq\emptyset$. Since $f$ is essentially smooth,
$\partial f$ is empty outside the interior of $\dom f$
by~\cite[Theorem~26.1]{rockafellar1970convex}. Therefore, $0<x_\rho<U$, and
the bounds need not be imposed as constraints. The last statement follows with $\rho=\rho_k$ and $x'=x^k$.
\end{proof}

\begin{proof}[Proof of Proposition~\ref{prop:reduced}]
Let $\cL_\cR(x_\cR)\coleq\cL(E(x_\cR))$ be the constraint map of~\eqref{eq:reduced}.
We first relate the two problems. By~\eqref{eq:reduced-rhs}, we have
$\hat q=q-\cL(\bar U)$. Since $\bar x=E(x_\cR)+\bar U$ and
$\inprod C{E(x_\cR)}=\inprod{C_\cR}{x_\cR}$, every $x_\cR\in\R^\cR$ satisfies
\begin{equation}\label{eq:assembled}
\cL(\bar x)-q=\cL_\cR(x_\cR)-\hat q,\qquad
\inprod C{\bar x}=\inprod{C_\cR}{x_\cR}+\inprod C{\bar U}.
\end{equation}
Moreover, $0\leq x_\cR\leq U_\cR$ implies $0\leq\bar x\leq U$, since $\bar x$
equals $0$ on $\cN_0$ and $U_{\cN_U}$ on $\cN_U\subseteq\cB$. Hence, by~\eqref{eq:assembled}, the
assembled vector of every feasible point of~\eqref{eq:reduced} is feasible
for~\eqref{eq:standard}.

We next compare the optimal values. Let $x_*$ be an optimal solution
of~\eqref{eq:standard} with $(x_*)_{\cN_0}=0$ and $(x_*)_{\cN_U}=U_{\cN_U}$,
which exists since the configuration is consistent. Then
$x_*=E((x_*)_\cR)+\bar U$, so by~\eqref{eq:assembled}, $(x_*)_\cR$ is
feasible for~\eqref{eq:reduced} and
$\inprod{C_\cR}{(x_*)_\cR}=f_*-\inprod C{\bar U}$. The feasible set
of~\eqref{eq:reduced} is nonempty, and it is compact, since it is closed and its assembled vectors lie in the bounded feasible set $\cK$ of~\eqref{eq:standard} by the first paragraph. Hence \eqref{eq:reduced} has an
optimal solution, and $f_\cR\leq f_*-\inprod C{\bar U}$.
Let $x_\cR$ be an optimal solution of~\eqref{eq:reduced}. Its assembled
vector $\bar x$ is feasible for~\eqref{eq:standard}, so
by~\eqref{eq:assembled},
$f_*\leq\inprod C{\bar x}=f_\cR+\inprod C{\bar U}$. Combining the two
inequalities yields $f_*=f_\cR+\inprod C{\bar U}=\inprod C{\bar x}$, and
hence $\bar x$ is an optimal solution of~\eqref{eq:standard}.
\end{proof}

\begin{proof}[Proof of Proposition~\ref{prop:certificate}]
\textup{(i)} The marginal and side constraint residuals of $\bar x$
in~\eqref{eq:standard} and of $x_\cR$ in~\eqref{eq:reduced} are
$\cL(\bar x)-q$ and $\cL_\cR(x_\cR)-\hat q$, which are equal
by~\eqref{eq:assembled}. Since $\bar s\geq0$, we have $\cA_\cI(\bar P)-c_\cI\leq\cA_\cI(\bar P)+\bar s-c_\cI$, and $t\mapsto t^+$ is nondecreasing, which gives the inequality.

\textup{(ii)} Since $\cN_U\subseteq\cB$, the set $\cN\setminus\cB$ is the
disjoint union of $\cR\setminus\cB$ and $\cN_0\setminus\cB$. Splitting the
squared norm over these sets gives~\textup{(ii)}.

\textup{(iii)} We first rewrite the dual objective value. Since
$\hat q=q-\cL(\bar U)$, $\cL^*(y)=C-S$ and $\bar U$ vanishes outside
$\cN_U$, we have
\begin{equation*}
q^\top y=\hat q^\top y+\inprod{\bar U}{C-S}
=\hat q^\top y+\inprod C{\bar U}-\sum_{\ell\in\cN_U}U_\ell S_\ell.
\end{equation*}
Since $\Theta=S^-$ on $\cB$, $\Theta=0$ outside $\cB$, and $\cB$ is the
disjoint union of $\cR\cap\cB$, $\cN_0\cap\cB$ and $\cN_U$, we have
\begin{equation*}
\inprod U\Theta=\sum_{\ell\in\cR\cap\cB}U_\ell S^-_\ell
+\sum_{\ell\in\cN_0\cap\cB}U_\ell S^-_\ell+\sum_{\ell\in\cN_U}U_\ell S^-_\ell.
\end{equation*}
Subtracting the second identity from the first and using
$S_\ell+S^-_\ell=S^+_\ell$ on $\cN_U$, we get by~\eqref{eq:violation}
\begin{equation*}
q^\top y-\inprod U\Theta=\hat q^\top y-\sum_{\ell\in\cR\cap\cB}U_\ell S^-_\ell
+\inprod C{\bar U}-\omega(y).
\end{equation*}
Subtracting this identity from
$\inprod C{\bar x}=\inprod{C_\cR}{x_\cR}+\inprod C{\bar U}$
in~\eqref{eq:assembled} and using $\inprod C{\bar x}=\inprod C{\bar P}$ gives~\eqref{eq:certgap}.
\end{proof}

\begin{proof}[Proof of Proposition~\ref{prop:step-dual}]
\textup{(i)} By the definition of $S(y)$,
\begin{equation*}
\Phi_k(y)=\rho_k\,\phi^*\big(G^k-C/\rho_k+\cL^*(y)/\rho_k\big)-q^\top y,
\end{equation*}
which is the composition of the smooth convex function $\phi^*$
in~\eqref{eq:conjugate} with an affine map, minus a linear function. Hence
$\Phi_k$ is smooth and convex. Differentiating~\eqref{eq:conjugate}
componentwise gives $\nabla\phi^*(G)_\ell=U_\ell/(1+e^{-G_\ell})$ on
$\cB$ and $\nabla\phi^*(G)_\ell=e^{G_\ell}$ elsewhere. Thus
$(\nabla\phi)^{-1}=\nabla\phi^*$, as used in~\eqref{eq:step-primal}.
The Hessian $\nabla^2\phi^*(G)$ is diagonal with the diagonal
$U_\ell e^{G_\ell}/(1+e^{G_\ell})^2$ on $\cB$ and
$e^{G_\ell}$ otherwise. At $G=G^k-S(y)/\rho_k$, we have
$\nabla\phi^*(G)=X_k(y)$, so these entries are the weights $H_k(y)$
in~\eqref{eq:weights}. The chain rule now gives~\eqref{eq:step-derivatives}.

\textup{(ii)} Let $x^+\coleq X_k(y^{k+1})$. By~\eqref{eq:step-primal}, we have
$0<x^+<U$, and by~\eqref{eq:step-system}, $x^+\in\cF$. By the
definition of $X_k$, the gradient of the convex function
$\Psi_k(\cdot,y^{k+1})$ in~\eqref{eq:lagrangian} vanishes at $x^+$, so
$x^+$ minimizes it. For $x\in\cF$, the last term of~\eqref{eq:lagrangian} vanishes. Hence
\begin{equation*}
\inprod Cx+\rho_kD_{\phi}(x,x^k)=\Psi_k(x,y^{k+1})\geq\Psi_k(x^+,y^{k+1})
=\inprod C{x^+}+\rho_kD_{\phi}(x^+,x^k),
\end{equation*}
so $x^+$ solves~\eqref{eq:bppa}. Since $D_\phi(\cdot,x^k)$ is strictly convex, this solution is unique, and $x^{k+1}=x^+$.
Finally,~\eqref{eq:step-primal} gives~\eqref{eq:mirror-update}.

\textup{(iii)} Let $f(x)\coleq\inprod Cx+\rho_kD_{\phi}(x,x^k)$. By
Proposition~\ref{prop:kernel}, the step~\eqref{eq:bppa} has a solution
$x^{k+1}$ with $0<x^{k+1}<U$, and the proof of
Proposition~\ref{prop:kernel} gives $0\in\nabla f(x^{k+1})+N_\cF(x^{k+1})$.
Since $\cF$ is affine, its normal cone is the range of $\cL^*$.
Hence $C+\rho_k(\nabla\phi(x^{k+1})-G^k)=\cL^*(y)$ for some $y$, that is,
$x^{k+1}=X_k(y)$. Since $x^{k+1}\in\cF$, this $y$
solves~\eqref{eq:step-system}.
\end{proof}

\section{Proofs of the convergence results}\label{sec:proofs}
\begingroup
In this appendix, we prove Lemma~\ref{prop:path},
Theorems~\ref{thm:rate} and~\ref{thm:termination} and
Corollary~\ref{cor:screen}. The proof of Theorem~\ref{thm:rate} has four
steps. Lemma~\ref{lem:sharp} bounds the
objective gap from below by the violation of the optimal face.
Lemma~\ref{prop:path} places the exact iterates on the
entropic path $x(\tau)$, and Lemmas~\ref{thm:primal-path}
and~\ref{thm:dual-path} estimate this path and its reduced costs.
Lemma~\ref{prop:exact} transfers these estimates to the exact
iterates.

\medskip
\par\noindent\tb{Notation.}
Let $\cP_*$ and $\cD_*$ be the primal and dual optimal sets, and let $\cZ_0$ and $\cZ_U$ be the sets of components at zero and at their upper bounds in every optimal solution, as in
Section~\ref{sec:identification}, and let $\cZ\coleq\cZ_0\cup\cZ_U$ and $\cN_*\coleq\cN\setminus\cZ$.
We use the constant
$u_{\max}\coleq\max\big(\{2\}\cup\{U_\ell\mid\ell\in\cB\}\cup\{x_\ell\mid x\in\cK,\ \ell\in\cN\}\big)$,
which is finite since the feasible set $\cK$ is bounded,
and the weight function $H(x)$ defined in~\eqref{eq:weights}.

\medskip
\par\noindent\tb{Sharpness.}\label{sec:proof-sharp}
We fix $y_{\rm r}=(\alpha_{\rm r},\beta_{\rm r},w_{\rm r})\in\operatorname{ri}\cD_*$ and $x_{\rm r}\in\operatorname{ri}\cP_*$, and write $S_{\rm r}\coleq S(y_{\rm r})$ with $S$ in~\eqref{eq:reduced-cost}. By
Lemma~\ref{thm:fixable},
\begin{equation*}
(S_{\rm r})_{\cZ_0}>0,\qquad (S_{\rm r})_{\cZ_U}<0,\qquad
(S_{\rm r})_{\cN_*}=0,\qquad 0<(x_{\rm r})_{\cN_*}<U_{\cN_*}.
\end{equation*}
We define
\begin{equation*}
\Upsilon(x)\coleq\sum_{\ell\in\cZ_0}x_\ell+\sum_{\ell\in\cZ_U}(U_\ell-x_\ell),\qquad
\sigma_*\coleq\min_{\ell\in\cZ}|(S_{\rm r})_\ell|>0
\end{equation*}
if $\cZ\neq\emptyset$, and $\sigma_*\coleq1$ otherwise.

\begin{lemma}[Sharpness]\label{lem:sharp}
For every feasible point $x\in\cK$ of~\eqref{eq:standard}, $\inprod Cx-f_*\geq\sigma_*\Upsilon(x)$, and the optimal solution set 
$\cP_*=\{x\in\cK\mid\Upsilon(x)=0\}$. Moreover, there is $\kappa_{\rm H}\geq1$
such that
\begin{equation}\label{eq:hoffman}
\min\{\|x-x'\|_1\mid x'\in\cP_*\}\leq\kappa_{\rm H}\Upsilon(x)\qquad(x\in\cK).
\end{equation}
\end{lemma}
\begin{proof}
We first show the identity~\eqref{eq:sharp-identity} below. Let $x\in\cK$
and $x_*\in\cP_*$. Since $C=S_{\rm r}+\cL^*(y_{\rm r})$, we have
$\inprod Cx=\inprod{S_{\rm r}}x+y_{\rm r}^\top\cL(x)$, and the same holds
for $x_*$. Since $\cL(x)=\cL(x_*)=q$, we have
$\inprod Cx-f_*=\inprod{S_{\rm r}}{x-x_*}$.
By the definitions of $\cZ_0$ and $\cZ_U$, $(x_*)_{\cZ_0}=0$ and
$(x_*)_{\cZ_U}=U_{\cZ_U}$. Substituting these relations and
$(S_{\rm r})_{\cN_*}=0$, we get
\begin{equation}\label{eq:sharp-identity}
\inprod Cx-f_*=\sum_{\ell\in\cZ_0}(S_{\rm r})_\ell x_\ell
+\sum_{\ell\in\cZ_U}|(S_{\rm r})_\ell|(U_\ell-x_\ell).
\end{equation}

We next derive the claims. Every term in~\eqref{eq:sharp-identity} is
nonnegative on $\cK$, and every weight is at least $\sigma_*$. Hence
$\inprod Cx-f_*\geq\sigma_*\Upsilon(x)\geq 0$. By \eqref{eq:sharp-identity}, $\inprod Cx=f_*$ holds if and
only if $\Upsilon(x)=0$. It follows that $\cP_*$ is the polyhedron defined by
the constraints of $\cK$ together with
\begin{equation*}
x_{\cZ_0}=0,\qquad x_{\cZ_U}=U_{\cZ_U}.
\end{equation*}
At a point $x\in\cK$, the constraints of $\cK$ hold, and the $\ell_1$-norm
of the violation of these additional equations is $\Upsilon(x)$. Hence
Hoffman's error bound~\cite{hoffman1952approximate} for this linear system
gives~\eqref{eq:hoffman}, where we may take $\kappa_{\rm H}\geq1$.
\end{proof}

\begin{lemma}[Modulus of continuity]\label{lem:modulus}
For all $x,x'$ with $0\leq x,x'\leq\min\{U,u_{\max}\}$ and
$t\coleq\|x-x'\|_1$, we have
\begin{equation*}
|\phi(x)-\phi(x')|
\; \leq\; 
\Omega(t)\coleq2t\log^+\frac{|\cN|u_{\max}}{t}+2t(2+\log u_{\max}),
\end{equation*}
where $\log^+v\coleq\max\{\log v,0\}$ for $v>0$ and $\Omega(0)\coleq0$. The function
$\Omega$ is nondecreasing on $[0,\infty)$.
\end{lemma}
\begin{proof}
We first bound the function of one variable $\xi\log\xi$. Since
$\log u_{\max}\geq0$, every $v\in(0,u_{\max}]$ satisfies
$|\log v|\leq\log(u_{\max}/v)+\log u_{\max}$. Let
$0\leq\xi<\xi'\leq u_{\max}$ and $t'\coleq\xi'-\xi$. Since $\log(u_{\max}/v)$ is
decreasing in $v$,
\begin{equation*}
\begin{aligned}
|\xi'\log\xi'-\xi\log\xi|&\leq\int_\xi^{\xi'}\big(|\log v|+1\big)\,dv
\leq\int_0^{t'}\log\frac{u_{\max}}{v}\,dv+t'(1+\log u_{\max})\\
&=t'\log\frac{u_{\max}}{t'}+t'(2+\log u_{\max}),
\end{aligned}
\end{equation*}
where $0\log(u_{\max}/0)\coleq0$.

We next sum over the components. Let $t_\ell\coleq|x_\ell-x'_\ell|\leq u_{\max}$.
For $\ell\in\cB$, the term of $\phi$ is the sum of $\xi\log\xi$ at $x_\ell$
and at $U_\ell-x_\ell$, and both arguments lie in $[0,u_{\max}]$. For
$\ell\notin\cB$, the term is $\xi\log\xi-\xi$. Since $t'\log(u_{\max}/t')\geq0$ for $t'\in[0,u_{\max}]$,
the bound above gives in both cases
\begin{equation*}
|\phi_\ell(x_\ell)-\phi_\ell(x'_\ell)|\leq2t_\ell\log\frac{u_{\max}}{t_\ell}+2t_\ell(2+\log u_{\max}),
\end{equation*}
where $\phi_\ell$ is the term of $\phi$ for the component $\ell$. The function
$t'\mapsto t'\log(u_{\max}/t')$ is concave on $[0,u_{\max}]$, so Jensen's inequality gives
$\sum_{\ell\in\cN}t_\ell\log(u_{\max}/t_\ell)\leq t\log(|\cN|u_{\max}/t)$, and this
logarithm is nonnegative since $t\leq |\cN|u_{\max}$. Summing the componentwise
bounds yields $|\phi(x)-\phi(x')|\leq\Omega(t)$.

Finally, $\Omega$ is continuous on $[0,\infty)$. On $(0,|\cN|u_{\max})$, the
derivative of its first term is $2\log(|\cN|u_{\max}/t)-2\geq-2$, and on
$(|\cN|u_{\max},\infty)$ the first term vanishes. The second term has slope
$2(2+\log u_{\max})\geq 4$. Hence $\Omega$ is nondecreasing.
\end{proof}

\medskip
\par\noindent\tb{Entropic path.}\label{sec:proof-path}
The following lemma places the exact BPPA iterates on the entropic regularization path of~\eqref{eq:standard}.

\begin{lemma}[Entropic path]\label{prop:path}
Suppose that Assumption~\ref{ass:interior} holds, let $0<x^0<U$, and let $\{x^k\}$
be generated by the exact steps~\eqref{eq:bppa} with $\rho_k>0$. Then,
for every $k\geq1$,
\begin{equation}\label{eq:path}
x^k=\argmin\big\{\inprod Cx+\tau_k^{-1}D_{\phi}(x,x^0)\;\big|\;x\in\cF\big\},
\end{equation}
where $\tau_k$ is as in~\eqref{eq:mirror-state}.
\end{lemma}
\begin{proof}
The set $\cF$ is the affine set
$\{x\mid\cL(x)=q\}$. A differentiable function that attains its minimum
over this set at a point has a gradient at this point that is orthogonal
to the null space of $\cL$, that is, a gradient in the range of $\cL^*$.
Conversely, for a convex function, a feasible point with such a gradient
is a minimizer.

Let $j\geq0$. By Proposition~\ref{prop:kernel}, $0<x^{j+1}<U$, so the
objective function of~\eqref{eq:bppa} is differentiable at $x^{j+1}$, and
there is $y^{j+1}$ such that
\begin{equation*}
C+\rho_j\big(\nabla\phi(x^{j+1})-\nabla\phi(x^j)\big)-\cL^*(y^{j+1})=0.
\end{equation*}
Dividing by $\rho_j$ and summing over $j=0,\ldots,k-1$ gives
\begin{equation*}
\nabla\phi(x^k)=\nabla\phi(x^0)-\tau_kC+\cL^*(\bar y^k),\qquad
\bar y^k\coleq\sum_{j=0}^{k-1}\frac{y^{j+1}}{\rho_j}.
\end{equation*}
Hence the gradient
$C+\tau_k^{-1}(\nabla\phi(x^k)-\nabla\phi(x^0))=\cL^*(\bar y^k/\tau_k)$ of the
objective function of~\eqref{eq:path} at $x^k$ lies in the range of
$\cL^*$. Since $x^k\in\cF$ and this objective function is strictly convex,
$x^k$ is its unique minimizer over $\cF$.
\end{proof}

For $\tau>0$, let
\begin{equation}\label{eq:path-tau}
x(\tau)\coleq\argmin\big\{\inprod Cx+\tau^{-1}D_{\phi}(x,x^0)\;\big|\;x\in\cK\big\},
\end{equation}
which is well defined and satisfies $0<x(\tau)<U$ by
Proposition~\ref{prop:kernel} with $\rho=1/\tau$ and $x'=x^0$. By
Lemma~\ref{prop:path}, the exact BPPA satisfies $x^k=x(\tau_k)$ for $k\geq1$. For the Shannon entropy without a reference point,
an explicit exponential bound on the distance of $x(\tau)$ to the optimal
face is given in~\cite[Theorem~1 and Corollary~1]{weed2018entropic}, and
the exponential convergence is shown asymptotically
in~\cite{cominetti1994exponential}. These results do not apply directly
here, since the reference point $x^0$ adds the $\tau$-dependent linear term
$-\tau^{-1}\inprod{\nabla\phi(x^0)}x$ to the objective function. The following
lemma extends that bound to the bounded kernel $\phi$ and a general reference
point. Its proof follows that
of~\cite[Theorem~1]{weed2018entropic}, with Lemmas~\ref{lem:sharp}
and~\ref{lem:modulus} in place of the vertex gap and the entropy range.

\begin{lemma}[Primal path]\label{thm:primal-path}
Suppose that Assumption~\ref{ass:interior} holds, let
$0<x^0<U$ and $G^0\coleq\nabla\phi(x^0)$, let $\kappa_{\rm H}$ be as
in~\eqref{eq:hoffman}, and let
\begin{equation*}
\begin{aligned}
\nu_0&\coleq\frac{\sigma_*}{2\kappa_{\rm H}},&\qquad
\Lambda_0&\coleq2(2+\log u_{\max})+\|G^0\|_\infty,\\
\Upsilon_{\max}&\coleq\max\Big\{|\cN|u_{\max},\ \max_{x\in\cK}\Upsilon(x)\Big\},&\qquad
M_0&\coleq\Upsilon_{\max}e^{\Lambda_0/2}.
\end{aligned}
\end{equation*}
\begin{enumerate}[label=(\roman*),leftmargin=*]
\item (Bound.) For every $\tau>0$,
\begin{equation*}
\Upsilon(x(\tau))\leq M_0e^{-\nu_0\tau}.
\end{equation*}
\item (Limit.) The Bregman projection
$x_{\rm B}\coleq\argmin\{D_{\phi}(x,x^0)\mid x\in\cP_*\}$ exists, satisfies
$0<(x_{\rm B})_{\cN_*}<U_{\cN_*}$, and $x(\tau)\to x_{\rm B}$ as
$\tau\to\infty$.
\end{enumerate}
\end{lemma}
\begin{proof}
\textup{(i)} Let $\tau>0$, $x\coleq x(\tau)$ and $\upsilon\coleq\Upsilon(x)$.
If $\upsilon=0$, there is nothing to prove, so let $\upsilon>0$. We first
bound the change of the Bregman distance. By~\eqref{eq:hoffman}, there is
$x'\in\cP_*$ with $t\coleq\|x'-x\|_1\leq\kappa_{\rm H}\upsilon$. Since $x,x'\in\cK$,
their components lie in $[0,\min\{U_\ell,u_{\max}\}]$, so Lemma~\ref{lem:modulus}
applies. By this lemma and the monotonicity of $\Omega$,
\begin{equation}\label{eq:Ddiff}
\begin{aligned}
D_{\phi}(x',x^0)-D_{\phi}(x,x^0)&=\phi(x')-\phi(x)-\inprod{G^0}{x'-x}\\
&\leq\Omega(t)+\|G^0\|_\infty t\leq\kappa_{\rm H}\upsilon\Big[2\log^+\frac{|\cN|u_{\max}}{\kappa_{\rm H}\upsilon}+\Lambda_0\Big].
\end{aligned}
\end{equation}
We next compare objective values. Since $x$ minimizes~\eqref{eq:path-tau}
and $x'\in\cK$, we have
\begin{equation*}
\inprod Cx+\tau^{-1}D_{\phi}(x,x^0)\leq f_*+\tau^{-1}D_{\phi}(x',x^0).
\end{equation*}
Together with Lemma~\ref{lem:sharp} and~\eqref{eq:Ddiff}, this gives
\begin{equation*}
\sigma_*\upsilon\leq\inprod Cx-f_*\leq\tau^{-1}\big[D_{\phi}(x',x^0)-D_{\phi}(x,x^0)\big]
\leq\tau^{-1}\kappa_{\rm H}\upsilon\Big[2\log^+\frac{|\cN|u_{\max}}{\kappa_{\rm H}\upsilon}+\Lambda_0\Big].
\end{equation*}
Dividing by $\kappa_{\rm H}\upsilon/\tau$ and using
$\sigma_*/\kappa_{\rm H}=2\nu_0$, we get
\begin{equation*}
2\nu_0\tau-\Lambda_0\leq2\log^+\frac{|\cN|u_{\max}}{\kappa_{\rm H}\upsilon}.
\end{equation*}
If $\tau>\Lambda_0/(2\nu_0)$, the left-hand side is positive, so the
logarithm is positive and
$\kappa_{\rm H}\upsilon\leq |\cN|u_{\max}e^{\Lambda_0/2}e^{-\nu_0\tau}$.
Since
$\kappa_{\rm H}\geq1$ and $|\cN|u_{\max}\leq\Upsilon_{\max}$, this gives
$\upsilon\leq M_0e^{-\nu_0\tau}$. If $\tau\leq\Lambda_0/(2\nu_0)$, then
$e^{-\nu_0\tau}\geq e^{-\Lambda_0/2}$, and
$\upsilon\leq\Upsilon_{\max}=M_0e^{-\Lambda_0/2}\leq M_0e^{-\nu_0\tau}$.

\textup{(ii)} We first show that $x_{\rm B}$ exists and is interior on
$\cN_*$. The set $\cP_*$ is nonempty, compact and convex, and
$D_{\phi}(\cdot,x^0)$ is continuous and strictly convex on it, so $x_{\rm B}$
exists and is unique. By the definitions of $\cZ_0$ and $\cZ_U$, all points
of $\cP_*$ coincide on $\cZ$. Hence $(x_{\rm B})_{\cN_*}$ minimizes the
function
$X\mapsto\sum_{\ell\in\cN_*}\big[\phi_\ell(X_\ell)-G^0_\ell X_\ell\big]$,
with the terms $\phi_\ell$ of $\phi$, over the polyhedron of the vectors
$X\in\R^{\cN_*}$ whose completion by $(x_{\rm B})_\cZ$ lies in $\cP_*$.
This function is essentially smooth, and the polyhedron contains
$(x_{\rm r})_{\cN_*}$, which lies in the interior of its domain. The
argument in the proof of Proposition~\ref{prop:kernel},
based on~\cite[Theorems~23.8 and~26.1]{rockafellar1970convex}, shows that
$0<(x_{\rm B})_{\cN_*}<U_{\cN_*}$.

We next show the convergence. Let $\tau>0$. Since $x(\tau)$
minimizes~\eqref{eq:path-tau}, $x_{\rm B}\in\cK$ and
$\inprod C{x(\tau)}\geq f_*=\inprod C{x_{\rm B}}$, we have
\begin{equation*}
0\leq \inprod C{x(\tau)}-f_*\leq\tau^{-1}(D_{\phi}(x_{\rm B},x^0)-D_{\phi}(x(\tau),x^0))\leq \tau^{-1}D_{\phi}(x_{\rm B},x^0),
\end{equation*}
and $D_{\phi}(x(\tau),x^0)\leq D_{\phi}(x_{\rm B},x^0)$.
Let $x_\infty$ be a limit point of $x(\tau)$ as $\tau\to\infty$, which exists
since $\cK$ is compact. Since $\inprod C\cdot$ and $D_{\phi}(\cdot,x^0)$  are
continuous on $\cK$, the two inequalities give $x_\infty\in\cP_*$ and 
$D_{\phi}(x_\infty,x^0)\leq D_{\phi}(x_{\rm B},x^0)$. By the uniqueness of
$x_{\rm B}$, $x_\infty=x_{\rm B}$. Hence $x(\tau)\to x_{\rm B}$.
\end{proof}

By Lemma~\ref{thm:primal-path}(ii), $H(x_{\rm B})_\ell>0$ for
$\ell\in\cN_*$. Let
$h_*\coleq\tfrac12\min_{\ell\in\cN_*}H(x_{\rm B})_\ell$,
and $h_*\coleq1$ if $\cN_*=\emptyset$. Since $H$ is continuous and
$x(\tau)\to x_{\rm B}$, there is $\hat\tau>0$ with
\begin{equation}\label{eq:h0}
H(x(\tau))_\ell\geq h_*\qquad\big(\ell\in\cN_*,\ \tau\geq\hat\tau\big).
\end{equation}

We use the following bound on weighted least squares. For a matrix
$B$ with full row rank, there is $\kappa_{\rm S}<\infty$,
depending only on $B$, with
\begin{equation}\label{eq:wls-bound}
\big\|(B\Diag(v)B^\top)^{-1}B\Diag(v)\big\|\leq\kappa_{\rm S}
\end{equation}
for every positive vector $v$ of matching dimension by~\cite{stewart1989scaled}, where $\Diag(v)$ is the diagonal matrix with diagonal $v$ and the result is stated for $B^\top$. We
fix rows of $\cL$ that form a basis of its row space, and write $\cG$
and $q_\cG$ for the corresponding rows of $\cL$ and $q$ and $r_\cG$ for
their number. Then $\{\cL^*(y)\}=\{\cG^*(z)\mid z\in\R^{r_\cG}\}$. The constraints $\cL(x)=q$ are equivalent to
$\cG(x)=q_\cG$, since every row of $\cL$ is a linear combination of the
rows of $\cG$ and the system $\cL(x)=q$ is consistent.

Recall that $G^0=\nabla\phi(x^0)$.
We define the accumulated shift
$\Gamma(\tau)\coleq G^0-\nabla\phi(x(\tau))$ for $\tau>0$.

\begin{lemma}[Dual path]\label{thm:dual-path}
Suppose that Assumption~\ref{ass:interior} holds
and $0<x^0<U$, and let
$\Gamma_{\max}\coleq\|C\|_\infty+ \kappa_{\rm S}\,\|\cG\|\,\|C\|$,
with $\kappa_{\rm S}$ of the weighted least-squares bound~\eqref{eq:wls-bound} for $B=\cG$.
\begin{enumerate}[label=(\roman*),leftmargin=*]
\item (Derivative.) The map $\Gamma$ is smooth on $(0,\infty)$, and
$\Gamma'(\tau)=S(\dot y(\tau))$ for a vector $\dot y(\tau)$ that
minimizes $\sum_{\ell\in\cN}H(x(\tau))_\ell S_\ell(y)^2$ over $y$. Moreover,
$\|\Gamma'(\tau)\|_\infty\leq\Gamma_{\max}$.
\item (Free components.) With $\hat\tau$ and $h_*$ of~\eqref{eq:h0},
\begin{equation*}
\|\Gamma'(\tau)_{\cN_*}\|_\infty\leq\|S_{\rm r}\|_\infty\Big(\frac{M_0}{h_*}\Big)^{1/2}e^{-\nu_0\tau/2}\qquad(\tau\geq\hat\tau).
\end{equation*}
\item (Limit.) The limit
$S_\infty\coleq\lim_{\tau\to\infty}\Gamma'(\tau)$
exists and equals $\lim_{\tau\to\infty}\Gamma(\tau)/\tau$. It satisfies
$S_\infty=S(y_\infty)$ for some $y_\infty\in\cD_*$, and
\begin{equation*}
(S_\infty)_{\cN_*}=0,\qquad(S_\infty)_\ell\geq\nu_0\ \ (\ell\in\cZ_0),\qquad
(S_\infty)_\ell\leq-\nu_0\ \ (\ell\in\cZ_U).
\end{equation*}
\end{enumerate}
\end{lemma}
\begin{proof}
\textup{(i)} We first represent the path by a smooth dual curve. Let
$\tau>0$. Since $0<x(\tau)<U$, the argument in the proof of
Lemma~\ref{prop:path} shows that the gradient
$C+\tau^{-1}(\nabla\phi(x(\tau))-G^0)$ of the objective function
of~\eqref{eq:path-tau} lies in the range of $\cL^*$, which is the range of
$\cG^*$. Hence there is $z(\tau)\in\R^{r_\cG}$, unique since $\cG^*$ is
injective, with
\begin{equation}\label{eq:dual-curve}
\nabla\phi(x(\tau))=G^0-\tau C+\cG^*(z(\tau)).
\end{equation}
Since $(\nabla\phi)^{-1}=\nabla\phi^*$ (proof of
Proposition~\ref{prop:step-dual}), \eqref{eq:dual-curve} and
$\cG(x(\tau))=q_\cG$ state that $z(\tau)$ is a zero of
\begin{equation*}
F(\tau,z)\coleq\cG\big(\nabla\phi^*(G^0-\tau C+\cG^*(z))\big)-q_\cG.
\end{equation*}
The map $F$ is smooth, and its derivative in $z$ is
$u\mapsto\cG(H\odot\cG^*(u))$, where $H$ is the vector $H(x)$ at
$x=\nabla\phi^*(G^0-\tau C+\cG^*(z))$. This derivative is positive
definite, since $H>0$ and $\cG$ has full row rank. By the implicit function
theorem, the zero of $F(\tau,\cdot)$ depends smoothly on $\tau$ near every
$\tau_0>0$, and by its uniqueness it equals $z(\tau)$. Hence $z(\tau)$, $x(\tau)$ and
$\Gamma(\tau)=\tau C-\cG^*(z(\tau))$ are smooth, and
$\Gamma'=C-\cG^*(\dot z)$.

We next identify $\Gamma'$. Since $\nabla^2\phi^*$ is diagonal with the
diagonal $H$, differentiating $x(\tau)=\nabla\phi^*(G^0-\Gamma(\tau))$
gives
\begin{equation*}
\frac{d}{d\tau}x(\tau)=-H\odot\Gamma'(\tau)
\end{equation*}
with $H=H(x(\tau))$.
Differentiating $\cG(x(\tau))=q_\cG$ then gives
$\cG\big(H\odot(C-\cG^*(\dot z))\big)=0$,
which is the normal equation of $\min_z\sum_{\ell\in\cN}H_\ell(C-\cG^*(z))_\ell^2$.
Let $\dot y(\tau)$ satisfy $\cL^*(\dot y)=\cG^*(\dot z)$. Then
$\Gamma'=S(\dot y)$, and since $\{\cL^*(y)\}=\{\cG^*(z)\}$, the vector
$\dot y$ minimizes $\sum_{\ell\in\cN}H_\ell S_\ell(y)^2$.

Finally, the normal equation gives
$\dot z=(\cG\Diag(H)\cG^*)^{-1}\cG\Diag(H)C$, where $\Diag(H)$ denotes the componentwise multiplication by $H$, so the weighted least-squares bound~\eqref{eq:wls-bound} gives
$\|\dot z\|\leq\kappa_{\rm S}\|C\|$. Hence
\begin{equation*}
\|\Gamma'\|_\infty\leq\|C\|_\infty+\|\cG^*(\dot z)\|\leq\|C\|_\infty+\|\cG\|\kappa_{\rm S}\|C\|=\Gamma_{\max}.
\end{equation*}

\textup{(ii)} We compare the weighted least-squares value of $\dot y$ with
that of $y_{\rm r}$. Let $\tau\geq\hat\tau$ and $H\coleq H(x(\tau))$. Every
component satisfies $H_\ell\leq x_\ell$, and every bounded component satisfies
$H_\ell\leq U_\ell-x_\ell$. Hence $\sum_{\ell\in\cZ}H_\ell\leq\Upsilon(x(\tau))$.
By~\eqref{eq:h0}, the minimality of $\dot y$ and $(S_{\rm r})_{\cN_*}=0$,
\begin{equation*}
h_*\|\Gamma'(\tau)_{\cN_*}\|^2\leq\sum_{\ell\in\cN}H_\ell\Gamma'_\ell(\tau)^2\leq\sum_{\ell\in\cN}H_\ell(S_{\rm r})_\ell^2
=\sum_{\ell\in\cZ}H_\ell(S_{\rm r})_\ell^2\leq\|S_{\rm r}\|_\infty^2\,\Upsilon(x(\tau)).
\end{equation*}
Lemma~\ref{thm:primal-path}(i) bounds $\Upsilon(x(\tau))$ by
$M_0e^{-\nu_0\tau}$, which gives~\textup{(ii)}.

\textup{(iii)} We first show that the limit exists. By the argument in the
proof of Lemma~\ref{prop:path}, \eqref{eq:dual-curve} together with
$\cG(x)=q_\cG$ and $0<x<U$ is necessary and sufficient for $x=x(\tau)$.
Hence the graph of $\tau\mapsto x(\tau)$ is the set of $(\tau,x)$ with
\begin{equation*}
\tau>0,\qquad\cG(x)=q_\cG,\qquad 0<x<U,\qquad
\exists z\in\R^{r_\cG}:\ \nabla\phi(x)-G^0+\tau C-\cG^*(z)=0.
\end{equation*}
The components of $\nabla\phi$ are $\log x_\ell$ or $\log x_\ell-\log(U_\ell-x_\ell)$,
so this set is defined by a first-order formula in the ordered field of
real numbers with the exponential function and real parameters. Thus
$\tau\mapsto x(\tau)$ is definable in the structure
$(\R,+,\cdot,<,\exp)$, and so are 
$\Gamma(\tau)$ and $\Gamma'(\tau)$, since $\Gamma'(\tau)$ is
the limit of difference quotients of $\Gamma$. This structure is o-minimal
by Wilkie's theorem~\cite{wilkie1996model}. By the monotonicity theorem for
o-minimal structures~\cite[Chapter~3, (1.2)]{vandendries1998tame}, every
definable function of one variable is monotone on some interval
$(t_1,\infty)$. Hence each component 
$(\Gamma'(\tau))_\ell$ has a limit 
$(S_\infty)_\ell$ in
$[-\infty,\infty]$ as $\tau\to\infty$, which is finite by~\textup{(i)}. Since
$\Gamma(\tau)/\tau=\Gamma(1)/\tau+\tau^{-1}\int_1^\tau\Gamma'(t)\,dt$ for
$\tau>1$, we also get $\Gamma(\tau)/\tau\to S_\infty$. Since $\Gamma'(\tau)$
lies in the closed affine subspace $\{S(y)\mid y\}$, we have
$S_\infty=S(y_\infty)$ for some $y_\infty$.

We next show the signs. By~\textup{(ii)}, $(S_\infty)_{\cN_*}=0$. Let
$\ell\in\cZ_0$. By Lemma~\ref{thm:primal-path}(i),
$x_\ell(\tau)\leq\Upsilon(x(\tau)) \leq M_0e^{-\nu_0\tau}$. If $\ell\notin\cB$, then
$\nabla\phi(x(\tau))_\ell=\log x_\ell(\tau)\leq\log M_0-\nu_0\tau$. If
$\ell\in\cB$, then $U_\ell-x_\ell(\tau)\geq U_\ell/2$ for large $\tau$, and
$\nabla\phi(x(\tau))_\ell\leq\log M_0+\log(2/U_\ell)-\nu_0\tau$. In both cases,
$\Gamma_\ell(\tau)=G^0_\ell-\nabla\phi(x(\tau))_\ell\geq\nu_0\tau-\gamma_\ell$ for
large $\tau$, with $\gamma_\ell$ independent of $\tau$, so
$(S_\infty)_\ell=\lim_{\tau\to\infty}\Gamma_\ell(\tau)/\tau\geq\nu_0$.
For $\ell\in\cZ_U\subseteq\cB$, we have
$U_\ell-x_\ell(\tau)\leq M_0e^{-\nu_0\tau}$ and $x_\ell(\tau)\geq U_\ell/2$ for
large $\tau$, so $\nabla\phi(x(\tau))_\ell\geq\log(U_\ell/2)-\log M_0+\nu_0\tau$
and $(S_\infty)_\ell\leq-\nu_0$.

Finally, we show $y_\infty\in\cD_*$. Let $\Theta\coleq S_\infty^-$ on $\cB$ and $\Theta\coleq0$
outside $\cB$. The unbounded components lie in $\cN_*\cup\cZ_0$, where
$S_\infty\geq0$, so $S_\infty +\Theta \geq 0$ and hence $(y_\infty,\Theta)$ is feasible for~\eqref{eq:dual}. The
point $x_{\rm B}\in\cP_*$ of Lemma~\ref{thm:primal-path}(ii) vanishes on
$\cZ_0$, which contains the components with $S_\infty>0$, and equals $U$ on
$\cZ_U$, which contains the components with $S_\infty<0$. Hence
$(x_{\rm B},(y_\infty,\Theta))$ satisfies the complementarity
conditions~\eqref{eq:complementarity} and is a KKT solution
of~\eqref{eq:standard}. Therefore, $y_\infty\in\cD_*$.
\end{proof}

\medskip
\par\noindent\tb{Exact steps.}\label{sec:proof-exact}
\begin{lemma}[Exact steps]\label{prop:exact}
Suppose that Assumption~\ref{ass:interior} holds, and let $\{(x^k,y^k)\}$ be generated by the exact
steps~\eqref{eq:bppa} from $0<x^0<U$ with $\rho_k>0$ and
$\tau_k\to\infty$.
\begin{enumerate}[label=(\roman*),leftmargin=*]
\item (Dual convergence.) $S(y^{k+1})\to S_\infty$, and, with $\hat\tau$
of~\eqref{eq:h0},
\begin{equation*}
\|S(y^{k+1})_{\cN_*}\|_\infty\leq\|S_{\rm r}\|_\infty\Big(\frac{M_0}{h_*}\Big)^{1/2}e^{-\nu_0\tau_k/2}
\qquad\text{whenever }\tau_k\geq\hat\tau.
\end{equation*}
\item (Finite identification.) There is $k_0\geq1$ with $\tau_{k_0}\geq\hat\tau$
such that every $k\geq k_0$ satisfies
\begin{equation*}
S_\ell(y^{k+1})>\tfrac12\nu_0\ \ (\ell\in\cZ_0),\qquad
S_\ell(y^{k+1})<-\tfrac12\nu_0\ \ (\ell\in\cZ_U).
\end{equation*}
\item (Residuals.) Let
\begin{equation*}
M_1\coleq(\sqrt{|\cN|}+|\cN|u_{\max})\|S_{\rm r}\|_\infty\Big(\frac{M_0}{h_*}\Big)^{1/2}+\Gamma_{\max}M_0.
\end{equation*}
With $\Theta\coleq S(y^{k+1})^-$ on $\cB$ and $\Theta\coleq0$ outside $\cB$, every $k\geq k_0$ satisfies
\begin{equation*}
\max\big\{\|S(y^{k+1})^-_{\cN\setminus\cB}\|,\ |\inprod C{x^{k+1}}-q^\top y^{k+1}+\inprod U\Theta|\big\}\leq M_1e^{-\nu_0\tau_k/2},
\end{equation*}
and hence $\eta^k\leq M_1e^{-\nu_0\tau_k/2}$.
\end{enumerate}
\end{lemma}
\begin{proof}
We first express the reduced costs by $\Gamma$. Let $k\geq1$. By
Lemma~\ref{prop:path}, $x^k=x(\tau_k)$ and $x^{k+1}=x(\tau_{k+1})$, so
$\nabla\phi(x^k)=G^0-\Gamma(\tau_k)$. The update~\eqref{eq:mirror-update} and $\rho_k=1/(\tau_{k+1}-\tau_k)$ give
\ifwide
\begin{equation}\label{eq:stepdual}
S(y^{k+1})=\rho_k\big(\nabla\phi(x^k)-\nabla\phi(x^{k+1})\big)=\frac{\Gamma(\tau_{k+1})-\Gamma(\tau_k)}{\tau_{k+1}-\tau_k}
=\frac1{\tau_{k+1}-\tau_k}\int_{\tau_k}^{\tau_{k+1}}\Gamma'(t)\,dt .
\end{equation}
\else
\begin{equation}\label{eq:stepdual}
\begin{aligned}
S(y^{k+1})&=\rho_k\big(\nabla\phi(x^k)-\nabla\phi(x^{k+1})\big)=\frac{\Gamma(\tau_{k+1})-\Gamma(\tau_k)}{\tau_{k+1}-\tau_k}\\
&=\frac1{\tau_{k+1}-\tau_k}\int_{\tau_k}^{\tau_{k+1}}\Gamma'(t)\,dt .
\end{aligned}
\end{equation}
\fi
Thus $S(y^{k+1})$ is an average of $\Gamma'$ over the interval
$[\tau_k,\tau_{k+1}]$, and in particular, $\|S(y^{k+1})\|_\infty\leq\Gamma_{\max}$ by
Lemma~\ref{thm:dual-path}(i).

\textup{(i)} By~\eqref{eq:stepdual}, $S(y^{k+1})-S_\infty$ is the average of
$\Gamma'-S_\infty$ over $[\tau_k,\tau_{k+1}]$. Since $\tau_k\to\infty$ and
$\Gamma'(t)\to S_\infty$ by Lemma~\ref{thm:dual-path}(iii), we get
$S(y^{k+1})\to S_\infty$. If $\tau_k\geq\hat\tau$, then every
$t\in[\tau_k,\tau_{k+1}]$ satisfies the bound of
Lemma~\ref{thm:dual-path}(ii), and $e^{-\nu_0t/2}\leq e^{-\nu_0\tau_k/2}$.
Averaging over $t$ gives the bound on $\cN_*$.

\textup{(ii)} By Lemma~\ref{thm:dual-path}(iii), there is
$\tilde\tau\geq\hat\tau$ with $\|\Gamma'(t)-S_\infty\|_\infty<\nu_0/2$ for
$t\geq\tilde\tau$. Choose $k_0\geq1$ with $\tau_{k_0}\geq\tilde\tau$. Since
$\tau_k$ is increasing, \eqref{eq:stepdual} gives
$\|S(y^{k+1})-S_\infty\|_\infty<\nu_0/2$ for $k\geq k_0$. The signs of
$S_\infty$ in Lemma~\ref{thm:dual-path}(iii) give the claim.

\textup{(iii)} We first express the residuals~\eqref{eq:residuals} by
$S\coleq S(y^{k+1})$ and $x\coleq x^{k+1}$. The step is exact, so
$\cL(x)=q$ and $0<x<U$. Hence $P^{k+1}$ satisfies the marginal and equality side constraints and $\cA_\cI(P^{k+1})=c_\cI-s^{k+1}<c_\cI$, so the relative primal infeasibility satisfies
$\eta_{\rm p}=0$. With $\Theta=S^-$ on $\cB$, the vector $S+\Theta$ equals
$S^+$ on $\cB$ and $S$ outside $\cB$, so the relative dual infeasibility
satisfies $\eta_{\rm d}\leq\|S^-_{\cN\setminus\cB}\|$, since the denominators in~\eqref{eq:residuals} are at least $1$. Since
$\inprod Cx=\inprod Sx+y^\top\cL(x)=\inprod Sx+q^\top y$, the primal and
dual objective values $p=\inprod C{P^{k+1}}=\inprod Cx$ and $d=q^\top y-\inprod U\Theta$
in~\eqref{eq:residuals} satisfy
\begin{equation}\label{eq:gap}
p-d=\inprod Sx+\inprod U\Theta=\sum_{\ell\in\cN\setminus\cB}S_\ell x_\ell+\sum_{\ell\in\cB}\big[S^+_\ell x_\ell+S^-_\ell(U_\ell-x_\ell)\big].
\end{equation}

We next bound $\eta_{\rm d}$ and the terms of~\eqref{eq:gap} for
$k\geq k_0$. By~\textup{(ii)}, $S^-=0$ on $\cZ_0$ and $S^+=0$ on $\cZ_U$.
Since $\cN\setminus\cB \subseteq\cN_*\cup \cZ_0$ by $\cZ_U\subseteq\cB$, and 
$\|S^-_{\cZ_0}\|=0$, we 
have $\|S^-_{\cN\setminus\cB}\|\leq \|S^-_{\cN_*}\|+\|S^-_{\cZ_0}\|\leq
\|S_{\cN_*}\|$.
Thus
$\eta_{\rm d}\leq\sqrt{|\cN|}\|S_{\cN_*}\|_\infty$. In~\eqref{eq:gap}, the
components in $\cN_*$ contribute at most $|\cN|u_{\max}\|S_{\cN_*}\|_\infty$,
since $x_\ell\leq u_{\max}$ and $U_\ell\leq u_{\max}$ on $\cB$. The components in
$\cZ_0$ contribute $S^+_\ell x_\ell\leq\Gamma_{\max}x_\ell$, and those in $\cZ_U$
contribute $S^-_\ell(U_\ell-x_\ell)\leq\Gamma_{\max}(U_\ell-x_\ell)$. Since
$\eta_{\rm g}\leq|p-d|$ and $\eta_{\rm d}\leq\|S^-_{\cN\setminus\cB}\|$, we get
\begin{equation*}
\eta^k\leq\max\{\|S^-_{\cN\setminus\cB}\|,|p-d|\}\leq(\sqrt{|\cN|}+|\cN|u_{\max})\|S_{\cN_*}\|_\infty+\Gamma_{\max}\Upsilon(x^{k+1}).
\end{equation*}
Since $\tau_k\geq\tau_{k_0}\geq\hat\tau$, \textup{(i)} bounds
$\|S_{\cN_*}\|_\infty$. Lemma~\ref{thm:primal-path}(i) gives
$\Upsilon(x^{k+1})\leq M_0e^{-\nu_0\tau_{k+1}}\leq M_0e^{-\nu_0\tau_k/2}$.
Substituting these bounds gives the bound in~\textup{(iii)}.
\end{proof}

\medskip
\begin{proof}[Proof of Theorem~\ref{thm:rate}]
The reduced costs $S(y^{k+1})=\rho_k(\nabla\phi(x^k)-\nabla\phi(x^{k+1}))$ are
determined by the iterates through~\eqref{eq:mirror-update}, so the
statements do not depend on the choice of the multipliers $y^{k+1}$.
Let $k_0$ be as in
Lemma~\ref{prop:exact}(ii), and set $\nu_*\coleq\nu_0/2$ and
$M_*\coleq\max\{1,M_1\}$. Then~\textup{(i)} follows from
Lemma~\ref{prop:exact}(ii), and~\textup{(ii)} follows from
Lemma~\ref{prop:exact}(iii).
\end{proof}

\begin{proof}[Proof of Corollary~\ref{cor:screen}]\label{proof:cor-screen}
Let $k_0$ and $\nu_*$ be as in the proof of Theorem~\ref{thm:rate},
and let $0<\zeta<\nu_*$. We show that the
fixing rule~\eqref{eq:screen} at $(x^{k+1},y^{k+1})$ returns
$\widehat\cZ_0=\cZ_0$ and $\widehat\cZ_U=\cZ_U$ for all large $k$. By
Theorem~\ref{thm:rate}(i), the reduced costs pass the sign tests
of~\eqref{eq:screen} on $\cZ_0$ and $\cZ_U$ for $k\geq k_0$. By
Lemmas~\ref{prop:path} and~\ref{thm:primal-path}(ii), $x^k$ converges to the
optimal solution $x_{\rm B}$, which vanishes on $\cZ_0$ and equals $U$ on
$\cZ_U$. Hence the value tests of~\eqref{eq:screen} hold for all large $k$,
and they hold for all $k$ at the unbounded components. Finally, by
Lemma~\ref{prop:exact}(i), the reduced costs of the components in $\cN_*$
tend to zero, so these components fail the sign tests for all large $k$.
\end{proof}

\begin{proof}[Proof of Theorem~\ref{thm:termination}]\label{sec:proof-termination}
\textup{(i)} The full phase stops after finitely many steps. Indeed,
if the last condition of~\eqref{eq:gate} fails for every $k\geq5$,
then $\chi_k\leq0.95\,\chi_{k-5}$ for these $k$, so $\chi_k\to0$
and the first condition holds after finitely many steps. We next show that the configuration changes only finitely
often. The shrinking is applied in finitely many steps. After the
last of them, every change of the configuration is a repair, which strictly enlarges $\cR$. Since
$\cR\subseteq\cN$, there are finitely many changes.

We next show that Algorithm~\ref{alg:main} stops under the last configuration $(\cR,\cN_0,\cN_U)$. Let $k'$ be its first step, and suppose that the algorithm does not stop. Since the configuration does not change, the pricing releases no component, so
\begin{equation*}
\cV(y^{k+1})=\emptyset\qquad\text{for all }k\geq k'
\end{equation*}
in~\eqref{eq:pricing}, and no pricing increases $\rho_k$. Hence line~\ref{alg:line-rho} gives $\rho_{k+1}\leq\theta_2\rho_k$, and $\tau_k-\tau_{k'}\to\infty$. By Section~\ref{sec:complete}, $0<x^{k'}_\cR<U_\cR$. By hypothesis, each step $k\geq k'$ is the exact BPPA step for~\eqref{eq:reduced} from $x^k_\cR$ with parameter $\rho_k$, and~\eqref{eq:reduced} satisfies Assumption~\ref{ass:interior}. Its feasible set is bounded, since its assembled vectors lie in $\cK$. Hence Lemma~\ref{prop:exact} applies to~\eqref{eq:reduced} from $x^{k'}_\cR$, with $(q,\cN)$ replaced by $(\hat q,\cR)$ and $\tau_k$ replaced by $\tau_k-\tau_{k'}$. The reduced costs of~\eqref{eq:reduced} are $S(y)_\cR$. By Lemma~\ref{prop:exact}(iii), there are $k_0\geq k'$, $M_1>0$ and $\nu_0>0$ such that every $k\geq k_0$ satisfies
\begin{equation*}
\max\Big\{\|S(y^{k+1})^-_{\cR\setminus\cB}\|,\ \Big|\inprod{C_\cR}{x^{k+1}_\cR}-\hat q^\top y^{k+1}+\sum_{\ell\in\cR\cap\cB}U_\ell S_\ell(y^{k+1})^-\Big|\Big\}\leq M_1e^{-\nu_0(\tau_k-\tau_{k'})/2}.
\end{equation*}

We transfer this bound to~\eqref{eq:lcot} by Proposition~\ref{prop:certificate} at $(x^{k+1}_\cR,y^{k+1})$. Since the step is exact, $\cL(E(x^{k+1}_\cR))=\hat q$ and $0<x^{k+1}_\cR<U_\cR$. By Proposition~\ref{prop:certificate}(i), $\bar P^{k+1}$ satisfies the marginal and equality side constraints and $\cA_\cI(\bar P^{k+1})\leq c_\cI$. Moreover $0\leq\bar x^{k+1}\leq U$, so $\eta_{\rm p}=0$. Since $\cV(y^{k+1})=\emptyset$, we have $S^-_{\cN_0\setminus\cB}=0$ and $\omega(y^{k+1})=0$. Hence, by Proposition~\ref{prop:certificate}(ii) and~(iii), the negative reduced costs of the unbounded components and the primal--dual gap of~\eqref{eq:lcot} before normalization equal the two quantities in the display. Since the denominators in~\eqref{eq:residuals} are at least $1$, $\eta^k\leq M_1e^{-\nu_0(\tau_k-\tau_{k'})/2}$ for $k\geq k_0$. Thus $\eta^k\to0$, and the stopping test in line~\ref{alg:line-stop} is met, which contradicts the assumption. Hence Algorithm~\ref{alg:main} stops under the last configuration.

The algorithm stops in line~\ref{alg:line-stop}, which evaluates
$\eta_{\max}$ for~\eqref{eq:lcot} at the output. Hence the output satisfies
$\eta_{\max}\leq{\rm tol}$.

\textup{(ii)} We next count the changes without shrinking. Then no component
leaves $\cR$. Every repair moves at least one component of the sets $\cN_0$
and $\cN_U$ formed by the identification~\eqref{eq:config-init} into
$\cR$, and this component does not return to $\cN_0\cup\cN_U$. Hence there are at most
$|\cN_0\cup\cN_U|$ repairs.

\textup{(iii)} Consider the iterates of Algorithm~\ref{alg:main} without the stopping test in line~\ref{alg:line-stop}. They do not depend on ${\rm tol}$, and by~\textup{(i)} their configuration settles at a step $k'$. For every ${\rm tol}$ below $\min\{\eta^k\mid k<k'\}$, the run with tolerance ${\rm tol}$ coincides with these iterates up to step $k'$, so $k'$, $\rho_{k'}$ and the constants $k_0$, $M_1$ and $\nu_0$ of the proof of~\textup{(i)} do not depend on ${\rm tol}$. Since $\rho_j\leq\theta_2^{\,j-k'}\rho_{k'}$ for $j\geq k'$, every $k\geq k'$ satisfies
\begin{equation*}
\tau_k-\tau_{k'}=\sum_{j=k'}^{k-1}\frac1{\rho_j}\geq\frac1{\rho_{k'}}\sum_{j=0}^{k-k'-1}\theta_2^{-j}=\frac{\theta_2^{-(k-k')}-1}{\rho_{k'}(\theta_2^{-1}-1)}.
\end{equation*}
If $k\geq k_0$ and this lower bound is at least $2\nu_0^{-1}\log(M_1/{\rm tol})$, then $\eta^k\leq{\rm tol}$ by the bound in the proof of~\textup{(i)}. Hence the algorithm stops at a step $k\leq\max\{k_0,k'+n_{\rm tol}\}$ with
\begin{equation*}
n_{\rm tol}\coleq\Big\lceil\log_{1/\theta_2}\Big(1+\frac{2\rho_{k'}(\theta_2^{-1}-1)}{\nu_0}\log\frac{M_1}{{\rm tol}}\Big)\Big\rceil=O\big(\log_{1/\theta_2}\log(1/{\rm tol})\big).
\end{equation*}
\end{proof}
\endgroup

\section{\texorpdfstring{Test problems and settings}{Test problems and settings}}\label{sec:app-problems}
This appendix gives the data of the test problems of Section~\ref{sec:num-problems} and one setting of the compared methods.

\begin{itemize}[leftmargin=*,itemsep=2pt,topsep=2pt]
\item A1 and A2 (OT on DOTmark images). We use images 1001 and 1002 of the
DOTmark classes WhiteNoise (random histograms) and ClassicImages (natural
images)~\cite{schrieber2016dotmark} at the resolutions $L=64$ and $L=128$, as
in~\cite{hou2026otbadmm}. We normalize each image by its total intensity,
discard normalized entries below $10^{-14}$ and renormalize, which
gives $m=n=L^2\in\{4096,16384\}$. The cost $C$ is the squared Euclidean distance of the
pixel positions in $\{1,\ldots,L\}^2$ divided by its maximum entry.
\item B1 (Capacity-constrained OT).
We use the data-generation code of~\cite{chu2023ieppa}. The entries
of $a$ and $b$ are independent and uniformly distributed on $(0,1)$,
normalized to sums one. The coordinates of the support points in $\R^3$
are drawn independently from a one-dimensional Gaussian mixture with
five components with means $-20,-10,0,10,20$, variance $5$ and random
weights, chosen separately for the source and the target points. The
cost $C$ is the squared Euclidean distance normalized by its maximum
entry, and $U\coleq2ab^\top$.
\item B2 (Capacity-constrained OT on a grid).
For an integer $L\geq2$, the source and target points are the points
$(i_1/(L-1),i_2/(L-1))$ of the unit square with $0\leq i_1,i_2<L$, and $C$
is the squared Euclidean distance. The marginals $a$, $b$ and the bound $U$ are generated as in B1.
\item C1 (Pareto transport).
The source and target points are the pixels $(i_1,i_2)$ of two $L\times L$ images,
placed at $(i_1/L,i_2/L)$. The cost $C$ is the Manhattan distance, and
the single inequality constraint $\inprod{A_1}P\leq c_1$ bounds the
squared Euclidean transport cost $A_1$. Let $c_{\min}\coleq\min\{\inprod{A_1}P\mid P\in\Pi(a,b)\}$
and let $c_{\max}$ be the smallest value of $\inprod{A_1}P$ over the
optimal solutions of the OT problem with cost $C$. We set $c_1\coleq(c_{\min}+c_{\max})/2$ and use images 1001 and 1002 of
the DOTmark class GRFmoderate~\cite{schrieber2016dotmark}. The resolutions and the normalization are those of A1 and A2.
\item C2 (Random assignment).
Let $a=b=e_n/n$, and let the entries of $C$, $A_1$ and $A_2$ be
independent and uniformly distributed on $[0,1]$. The side constraints
are $\inprod{A_1}P\leq1/2$ and $\inprod{A_2}P=1/2$.
\item C3 (Balanced allocation).
Let $a=b=e_n/n$, and let the entries of $C$ be independent and
uniformly distributed on $[0,1]$. With the subgroups $\cS_A\coleq[n/8]$
and $\cS_B\coleq[n/4]\setminus[n/8]$, define $g\in\R^n$ by
\begin{equation*}
g_j\coleq\begin{cases}n/|\cS_A|&\text{on }\cS_A,\\-n/|\cS_B|&\text{on }\cS_B,\\0&\text{otherwise}.\end{cases}
\end{equation*}
The problem imposes the $n$ row-wise balance constraints
$(Pg)_i=0$, $i\in[n]$.
\item C4 (Stochastic ranking).
Let $a=b=e_n/n$, and let $h,v\in\R^n$ have independent entries uniformly
distributed on $[0,1]$. Row $i$ of $P$ corresponds to the ranking position $i$, and column $j$ corresponds to the item $j$ with the attribute $v_j$. The cost is $C_{ij}\coleq-h_j/(\log_2(i+1)\max_{j'}h_{j'})$,
and the row-wise constraints $(Pv)_i\geq0.3/n$ for the positions
$i<n/20$ require a minimum attribute at the first $\lceil n/20\rceil-1$
positions.
\item D1 (Capacity-constrained OT with five side constraints). The
marginals $a$, $b$ and the bound $U$ are generated as in B1. The support points in $\R^3$ are drawn independently from the Gaussian mixture with two components of equal weights, means $(\pm1,0,0)^\top$ and covariance $I_3/4$, and the cost $C$ is the squared Euclidean distance normalized by its maximum entry. As in C1, the inequality
constraint $\inprod{A_1}P\leq c_1$ bounds a second transport cost with
$c_1\coleq(c_{\min}+c_{\max})/2$ defined as in C1 over the bounded
transport matrices $P\in\Pi(a,b)$ with $P\leq U$. This second cost is the normalized Manhattan
distance of the support points. As in~\cite[Section~5]{tang2024constrained}, three
further inequality constraints $\inprod{A_k}P\leq c_k$ with $k=2,3,4$ and
one equality constraint $\inprod{A_5}P=c_5$ have matrices with
independent entries uniformly distributed on $[0,1]$, and
$c_k\coleq\inprod{A_k}{ab^\top}$, $k=2,\ldots,5$.
\item D2 (Balanced allocation with capacities). The data and the
balance constraints are those of C3, with the upper bound
$U\coleq2ab^\top$~\cite{chu2023ieppa,wu2023double}.
\item D3 (Stochastic ranking with capacities). The data are those of
C4, with $U\coleq2ab^\top$ and the constrained positions $i\leq\lceil n/20\rceil$. We set the threshold of each
constrained position $i$ to the midpoint of $(P_{\rm OT}v)_i$ and of the
largest value of $(Pv)_i$ over the bounded transport matrices. The
matrix $P_{\rm OT}$ is the computed optimal solution of 
D3 without its side
constraints, that is, of the bounded OT problem with $U=2ab^\top$, and the largest value of $(Pv)_i$ equals $2/n^2$ times the
sum of the $n/2$ largest entries of $v$.
\end{itemize}

In tier H, the penalty parameter of BADMM and BADMM-2D is fixed at its initial value $0.1$ in~\cite{hou2026otbadmm}, since their adaptive rule decreases it until $\eta_{\max}$ stagnates near $10^{-6}$.

\end{document}